\documentclass[reqno]{amsart}
\usepackage{pgfplots}
\usepackage{tikz}
\usetikzlibrary{graphs}
\usepackage{epsfig}
\usepackage{graphicx}
\usetikzlibrary{decorations.markings}
\usepackage{amsmath}
\usepackage{amssymb,latexsym}
\usepackage{amsthm}
\usepackage{mathrsfs}
\usepackage{subfig}
\usepackage[colorlinks,citecolor=blue]{hyperref}
\usepackage{caption}
\usepackage{color}

\newtheorem{definition}{Definition}
\newtheorem{theorem}{Theorem}[section]
\newtheorem{lemma}{Lemma}[section]

\newtheorem{remark}{Remark}

\begin{document}
\baselineskip 17pt

\title[The period function of generalized Lotka-Volterra Systems]
{The period function of quadratic generalized Lotka-Volterra Systems with complex invariant lines}

\author[C. Liu, T. Long]{Changjian Liu, Teng Long$^*$}

\address{Changjian Liu\newline
School of Mathematics (Zhuhai), Sun Yat-sen University. Zhuhai 519082, China}
\email{liuchangj@mail.sysu.edu.cn}

\address{Teng Long\newline
School of Mathematics and Computational Science, Xiangtan University, Xiangtan 411105, China}
\email{longteng@xtu.edu.cn}

\date{}


\begin{abstract}
This paper is devoted to the monotonicity of the period function of the planar generalized quadratic Lotka-Volterra systems. By making some suitable transformations, we transform the systems and simplify the first integral into the form $H(x,y)=F(x)(1+G(y))$. Here $F(x)$, $G(y)$ are analytic in some open intervals. With the help of the special form of the first integral, we prove that the period function of the planar generalized quadratic  Lotka-Volterra systems with complex invariant lines is monotonically increasing.
To date, among the conjectures proposed by Chicone [C. Chicone, review in MathSciNet, ref. 94h:58072] concerning the monotonicity of the period function of quadratic systems, the Hamiltonian systems ($Q_3^H$), the codimension four systems ($Q_4$), the generalized Lotka-Volterra systems ($Q_3^{LV}$), and the Hamiltonian triangle case have all been completely solved; only the reversible systems ($Q_3^R$) remain not fully resolved.
\end{abstract}
\maketitle

\section{Introduction}

An isolated singular point is called a \emph{center} if it has a punctured neighborhood in which every trajectory is a closed orbit surrounding the singular point. The maximal such punctured neighborhood is called \emph{the period annulus} of the center and we denote it by $\mathcal{P}$. The period annulus can be parameterized by $\{\gamma_h:h\in(a,b)\}$, where $\gamma_h\subset\{(x,y)| \ H(x,y)=h,h\in(a,b)\}$ is a period orbit in $\mathcal{P}$ and $H(x,y)$ is the Hamiltonian function (or the first integral) of a smooth (or analytic) planar Hamiltonian (or integrable) system. Each $\gamma_h$ is a periodic orbit of the system whose minimal period $T$ depends on $h$, thus defining a \emph{period function} $T(h)$ parameterized by the same parameter $h\in(a,b)$.
A value $h_0\in(a,b)$ is called a critical point of the period function if $T'(h_0)=0$. The corresponding periodic orbit $\gamma_{h_0}$ is called a critical periodic orbit, and $T(h_0)$ is called a \emph{critical period}. If the period function is strictly increasing or strictly decreasing, it is said to be monotone. A center is said to be isochronous if the period function is a constant, or equivalently, if $T'(h)\equiv0$ on $(a,b)$.

In many applications, the period function has a specific interpretation, so it is important to know whether it is constant (isochronous), monotonic, or has local minima or maxima. The study of isochronous systems dates back at least to Galileo, who discovered the isochronism of small oscillations of a simple pendulum in 1632; its period formula was given by Huygens in 1673; see p.72 of \cite{Whittaker93}. Isochronous centers have also attracted considerable attention; see \cite{Chavarriga99,Du08,Llibre15} for related results. The study of the period function is also related to solutions of boundary value problems for differential equations; see, for example, Section 5 of \cite{Chicone1}. Moreover, the study of Abelian integrals and the study of the period function are related. First, studying the number of critical points of the period function by perturbing an isochronous center within a class of integrable systems is analogous to studying the number of zeros of Abelian integrals by perturbing an integrable system within a class of systems. Second, the study of period functions can assist in the study of Abelian integrals \cite{Chen06,Chen061,Chow02,Dumotier01,Iliev04}. In recent years, some scholars have also found that the monotonicity of the period function plays an important role in studying the orbital stability of traveling wave solutions of nonlinear evolution equations; see \cite{Chen23,Geyer17,Geyer22,long23}.

We know that the center of the planar linear system must be an isochronous center. What follows naturally is to consider the centers of planar quadratic systems.
At the end of the twentieth century, zoladek \cite{Z94} and Iliev \cite{Iliev} proposed complete classification conditions for centers of quadratic systems. Iliev divided the quadratic systems having at least one center into the following five cases:
\begin{equation}\label{or}
\begin{aligned}
(1)&\dot z=-iz-z^2+2|z|^2+(b+ic)\bar z^2,
&&\text{Hamiltonian }(Q_3^H);\\
(2)&\dot z=-iz+az^2+2|z|^2+b\bar z^2,
&&\text{reversible }(Q_3^R);\\
(3)&\dot z=-iz+4z^2+2|z|^2+(b+ic)\bar z^2,
|b+ic|=2,
&&\text{codimension-four }(Q_4);\\
(4)&\dot z=-iz+z^2+(b+ic)\bar z^2,
&&\text{generalized Lotka-Volterra }(Q_3^{LV});\\
(5)&\dot z=-iz+\bar z^2,
&&\text{Hamiltonian triangle},
\end{aligned}
\end{equation}
where $a,b,c\in\mathbb R$ and $z=x+iy$.

For quadratic centers, Chicone and Jacobs \cite{Chicone2} completely characterized the bifurcations of critical periods from the inner boundary of the period annulus throughout the quadratic family. Building on these results, Chicone \cite{Chicone3} conjectured that reversible centers $(Q_3^R)$ have at most two critical periods, whereas centers in the other four families have monotonic period functions.

Substantial progress has been made toward this conjecture. Coppel and Gavrilov \cite{Coppel} established the monotonicity of the period functions for the Hamiltonian family $Q_3^H$ and the Hamiltonian triangle, while Zhao \cite{Zhao} proved monotonicity for the family $Q_4$. For the reversible family $Q_3^R$, the authors of \cite{Mardesic} established monotonicity near the outer boundary in certain cases and investigated the bifurcation of critical periods from that boundary. They also proposed a complete conjectural bifurcation diagram for the period function. Subsequently, the bifurcation diagram for a subfamily of $Q_3^R$ was studied extensively in \cite{Gasull,Li22,Manosas,Marin2022,Jordi2}. Among them, for reversible Lotka-Volterra systems \eqref{or} (i.e., $c=0$, $b\neq0$ for $Q_3^{LV}$ ), reference \cite{Li22} discussed the monotonicity of the period function in the case using a different method.
Unfortunately, however, this conjecture has not yet been completely proved.

The period function of the classical Lotka-Volterra system
$$
\dot{x}=(A-By)x,\qquad \dot{y}=(Cx-D)y
$$
has been shown to be monotonically increasing, see references \cite{Rothe,Schaaf,Waldvogel}.
The period function of the quadratic generalized Lotka-Volterra systems ($Q_3^{LV}$) have also attracted considerable attention from many scholars, for example: Gasull, Guillamon and Villadelprat \cite{Gasull} considered the following generalized Lotka-Volterra systems of the form
\begin{equation}\label{1}
\left\{\begin{aligned}
  &\dot{x}=-y-bx^2-cxy+by^2,\\
  &\dot{y}=x+Axy,
     \end{aligned}
  \right.
\end{equation}
which is equivalent to the generalized Lotka-Volterra system $Q^{LV}_{3}$  proposed in Iliev \cite{Iliev}.  They proved that if $A=0$, the period function is monotone increasing. In fact, for $A\neq0$, the case can be reduced to $A=1$. Villadelprat \cite{Jordi 1} proved that the period function is monotonically increasing near the
inner and outer boundaries, meanwhile, for the case of $b(b+1)(c^2+4b(b+1))=0$, the period function is globally monotone increasing.

In addition, Long et al. \cite{Long22} considered the period function for the following generalized Lotka-Volterra systems:
\begin{equation}\label{LV}
\left\{\begin{aligned}
  &\dot{x}=y+2cxy+(1+b)(x^2-y^2),\\
  &\dot{y}=-x+2xy,
     \end{aligned}
  \right.
\end{equation}
which can be changed into the system \eqref{1} with nonzero $A$. Here, denote by $H(x,y)$ the first integral, and define $\mathcal{P}$ to be the period annulus of the center $(x_0,y_0)$.  For $h\in H(\mathcal{P})=(0,h_s)$, we denote by $\gamma_h$ a periodic orbit inside the energy level $H(x,y)=h$, and by $T(h)$ the (minimum) period of $\gamma_h$. Obviously, the center at $(b,c)=(0,0)$ is isochronous.

Let $\bar{\vartriangle}=b^2+c^2-1$.
For the generalized Lotka-Volterra systems $z=-iz+z^2+(b+ic)\bar z^2$ ($Q_3^{LV}$), the parameter regions $Q_1=\{(b,c)|\bar{\vartriangle}<0, \  (b,c)\neq(0,0)\}\setminus\{(b,0)|b\in[\frac{1}{3},1)\}$ and $Q_2=\{(b,c)|\bar{\vartriangle}\geq0\}$ $\cup\{(b,0)|b\in[\frac{1}{3},1)\}$ in the $(b,c)$-plane are referred to as \textit{the case with complex invariant lines} and \textit{the case with real invariant lines}, respectively (see Figure \ref{gamma}). Specifically, in the case of $Q_2$ the generalized Lotka-Volterra systems has no complex invariant lines, for example: for case $\bar{\vartriangle}=b^2+c^2-1>0$ ($b\neq\pm1$, $c\neq0$), the first integral is
$$
H(x,y)=\frac{1}{2(b-1)}(2y-1)X^{\frac{\frac{c}{\sqrt{\bar{\vartriangle}}}-1}{b+1}}
Y^{\frac{-\frac{c}{\sqrt{\bar{\vartriangle}}}-1}{b+1}},
$$
and there are three real invariant lines
$$X=(b+1)y-(c+\sqrt{\bar{\vartriangle}})x-1=0,$$ $$Y=(b+1)y-(c-\sqrt{\bar{\vartriangle}})x-1=0,$$
and $2y-1=0$. For the case $Q_1$, however, the generalized Lotka-Volterra systems contains complex invariant lines. For example: for case $\vartriangle=1-b^2-c^2>0$ ($b\neq0$, $c\neq0$), let $X=(1+b)y-cx-1$, $Y=\sqrt{\triangle}x$. The first integral of systems \eqref{LV} is given as follows:
$$H(x,y)=\frac{1}{2(b-1)}(2y-1)\big(X^2+Y^2\big)^{(-\frac{1}{b+1})}
\exp{(-\frac{2c}{(b+1)\sqrt{\triangle}}\arctan{\frac{Y}{X}})},$$
And there are two complex invariant lines
$$(b+1)y-(c+\sqrt{\vartriangle}i)x-1=0,$$
and
$$
(b+1)y-(c-\sqrt{\vartriangle}i)x-1=0.
$$

\tikzset{
   flow/.style =
   {decoration = {markings, mark=at position #1 with {\arrow{>}}},
    postaction = {decorate}
   }}

\captionsetup{font={scriptsize}}

\tikzset{global scale/.style={
    scale=#1,
    every node/.append style={scale=#1}
  }
}
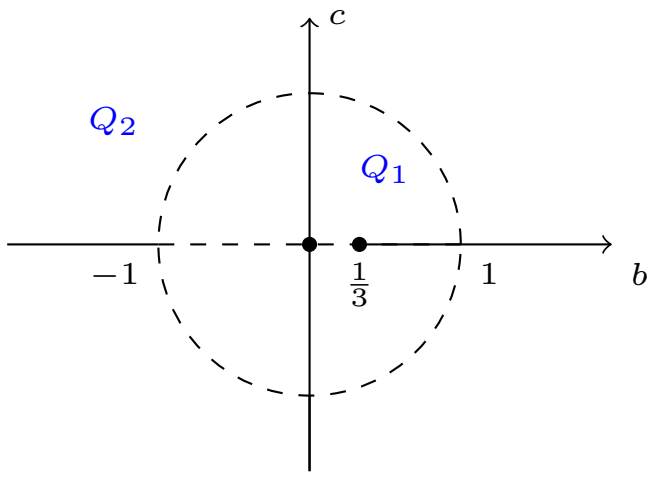
\begin{figure}[htb]
\centering
\begin{tikzpicture}[global scale=1]
\fill[black](0.33,0)circle(0.05);
\fill[black](0,0)circle(0.05);
\draw  (-2,0)--(-1,0);
\draw  (0,-1)--(0,-1.5);
\draw [->] (1,0)--(2,0)node[below right]{\tiny $b$};
\draw [->] (0,-1.5)--(0,1.5)node[right]{\tiny $c$};
\draw[dashed]  (-1,0)--(1,0);
\draw[dashed]  circle(1);
\draw(-1,0)node[below left]{\tiny $-1$};
\draw(1,0)node[below right]{\tiny $1$};
\draw(0.33,0)node[below]{\tiny $\frac{1}{3}$};
\draw(0.33,0)--(1,0);
\draw(-1,0.6)node[above left,blue]{\tiny$Q_2$};
\draw(0.5,0.5)node[blue]{\tiny$Q_1$};
\end{tikzpicture}
\caption{Diagram of $Q_1$ and $Q_2$}
\label{gamma}
\end{figure}

Long et al. \cite{Long22} proved that the period function of the center of the generalized Lotka-Volterra systems \eqref{LV} in the case $Q_2$ is monotonically increasing. These results have contributed to the resolution of the conjecture in \cite{Chicone3}; however, the case of $Q_1$ remains unsolved.
Therefore this paper aims, motivated by \cite{Long22}, to consider the period function of the generalized Lotka-Volterra systems \eqref{or} with complex invariant lines (i.e., the case of $Q_1$). By different methods, we prove the main result in this paper as follows:

\begin{theorem}\label{Thm 1}
The period function of the center of the generalized Lotka-Volterra systems ($Q_3^{LV}$) \eqref{or} in the case $Q_1$ is monotonically increasing.
\end{theorem}

\begin{remark}
In the case  $Q_1=\{(b,c)|\bar{\vartriangle}<0,\  b,c\neq0 \}\setminus\{(b,0)|b\in[\frac{1}{3},1)\}$,  for simplicity, we denote $\vartriangle=-\bar{\vartriangle}=1-b^2-c^2>0$. In the following proof, we will discuss the monotonicity of the period function of the center of the generalized Lotka-Volterra systems \eqref{or} with complex invariant lines in four cases: (i) $0<b<1$, $c\in(-1,0)\cup(0,1)$; (ii) $-1<b<0$, $c\in(-1,0)\cup(0,1)$; (iii) $-1<b<0$, $c=0$ and (iv) $0<b<\frac{1}{3}$, $c=0$. Besides the above four cases, we still have the case $b=0, c\in(-1,0)\cup(0,1)$ left unverified. For case (i), it suffices to set
$b=0$, and a similar proof can readily yield the monotonicity of the period function. Therefore, we do not give a separate detailed proof here.
At this point, the monotonicity of the period function of the generalized Lotka-Volterra systems has been completely resolved.
\end{remark}

The paper is organized as follows. In Section 2, we first perform some transformations the generalized Lotka-Volterra systems \eqref{or} with complex invariant lines so that its first integral takes the special form $H(x,y)=F(x)+F(x)G(y)$. In Section 3, we propose a new criterion to discuss the monotonicity of the period function in the case where the first integral has this special form. The proofs of the main results are presented in Section 4.

\section{Transformation of Generalized Lotka-Volterra Systems with complex invariant lines}\label{sect-2}
In this section, by making some transformations we transform the system \eqref{LV} with complex invariant lines into a new system, which has the function
\begin{equation}\label{first}
H(x,y)=F(x)+F(x)G(y),
\end{equation}
as its first integral and the function
\begin{equation}\label{general}
T(h)=\int_{\gamma_h}\frac{g(x)}{y}dx, \ h\in(h_0,h_s),
\end{equation}
as its the period function, where $F(x)$, $G(y)$ and $g(x)$ are analytic in some open intervals.

In what follows, we perform some coordinate transformations on the generic Lotka-Volterra systems and the reversible  Lotka-Volterra systems, respectively.

\subsection{The generic Lotka-Volterra systems with complex invariant lines}

For the case: $\triangle=1-b^2-c^2>0$ ($c\neq0$), we recall the systems \eqref{LV}
\begin{equation*}
\left\{\begin{aligned}
  &\dot{x}=y+2cxy+(1+b)(x^2-y^2),\\
  &\dot{y}=-x+2xy.
     \end{aligned}
  \right.
\end{equation*}
In such a case, there are three invariant lines $f_+(x,y)=(b+1)y-(c+\sqrt{\vartriangle}i)x-1=0$ (complex), $f_-(x,y)=(b+1)y-(c-\sqrt{\vartriangle}i)x-1=0$ (complex) and  $2y-1=0$ (real).
By the change $z=1-(b+1)y$, $u=\frac{x}{1-(b+1)y}$, the system (\ref{LV}) takes the form
\begin{equation}\label{lv2}
\left\{\begin{aligned}
  &\dot{z}=z(2z+b-1)u,\\
  &\dot{u}=\frac{1}{b+1}(z-1)\big((b^2-1)u^2-2cu-1\big).
     \end{aligned}
  \right.
\end{equation}
with the first integral
\begin{equation}\label{first2}
H(z,u)=F_1(z)+F_2(u),
\end{equation}
where
$$F_1(z)=2\ln(z)-(b+1)\ln(2z+b-1), $$

\begin{align*}
F_2(u)&=\ln(u^2-b^2u^2+2cu+1)\\
&-\frac{2c}{\sqrt{\vartriangle}}
\Big(\arctan(\frac{(1-b^2)u+c}{\sqrt{\vartriangle}})-\arctan(\frac{c}
{\sqrt{\vartriangle}})\Big).
\end{align*}
It is easy to check that $F'_1(z)=\frac{2(z-1)(1-b)}{z(2z+b-1)}$,  $F'_2(u)=\frac{2(b^2-1)u}{b^2u^2-2cu-u^2-1}$, and $F''_2(u)=\frac{2(1-b^2)(b^2u^2-u^2+1)}{(b^2u^2-2cu-u^2-1)^2}$.
In this case, it is easy to see that the center is $(z_0,u_0)=(1,0)$.
Moreover, let $l(u):=1+2cu+u^2-b^2u^2$.  And it is clear that $l(u)>0$.

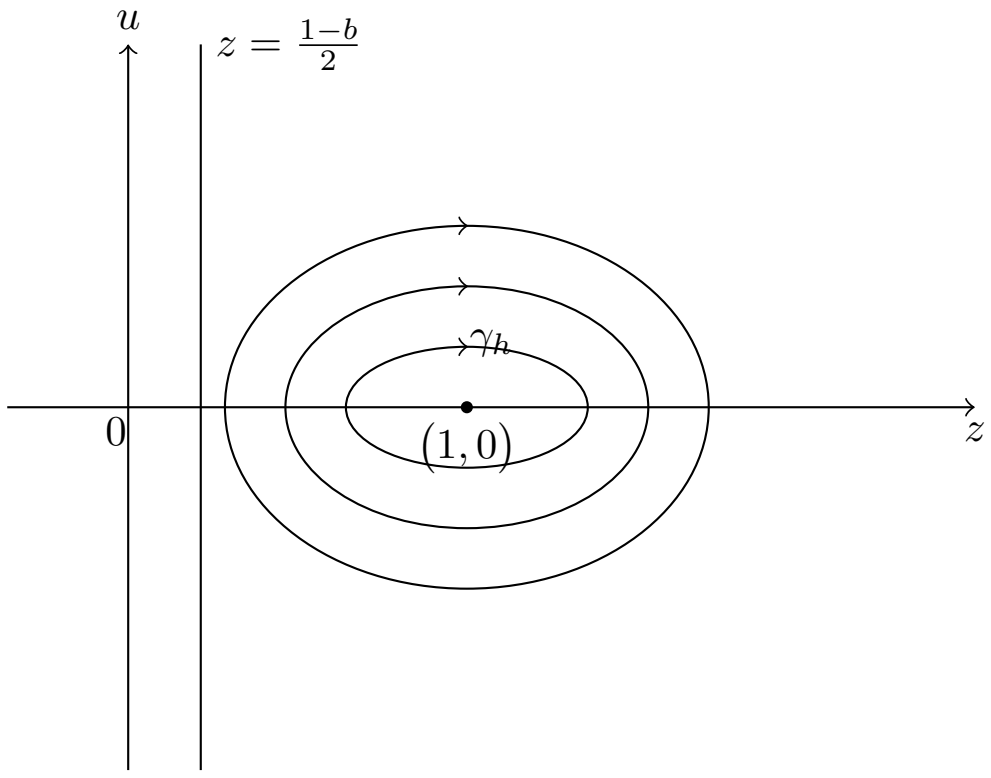
\begin{figure}[htb]
\centering
\begin{tikzpicture}[global scale=0.8]
\draw [->] (-1,0)--(7,0)node[below]{$z$};
\draw [->] (0,-3)--(0,3)node[above]{$u$};
\draw (0.6,-3)->(0.6,3);
\draw (0.6,3)node[right]{$z=\frac{1-b}{2}$};
\draw (2.8,0)ellipse [x radius=1, y radius=0.5];
\draw (2.8,0)ellipse [x radius=1.5, y radius=1];
\draw (2.8,0)ellipse [x radius=2, y radius=1.5];
\draw [->] (2.8,0.5)--(2.81,0.5);
\draw [->] (2.8,1)--(2.81,1);
\draw [->] (2.8,1.5)--(2.81,1.5);
\fill[black] (2.8,0)circle(0.05);
\draw (-0.1,-0.2)node{$0$};
\draw (2.8,0)node[below]{$\big(1,0\big)$};
\draw(2.7,0.3)node[above right]{$\gamma_{h}$};
\end{tikzpicture}
\caption{Diagram of the period annulus of the center $(1,0)$, where $\gamma_h$ is a periodic orbit surrounding the center, lying at the energy level $\bar{H}(z,u)=h$.}
\label{f1}
\end{figure}

Now we rewrite the first integral \eqref{first2} in the following form
\begin{equation}\label{nH}
\bar{H}(z,u)=F(z)+F(z)\cdot G(u),
\end{equation}
where
$$F(z)=\exp^{F_1(z)}=z^2\big(2z+b-1\big)^{-(b+1)},$$
and
$$
G(u)=\exp^{F_2(u)}-1.
$$
And it is easy to check that $G(0)=G'(0)=0$, $G''(0)>0$, $F'(z)>0$ for $z\in(1,+\infty)$, $F'(z)<0$ for $z\in(\frac{1-b}{2},1)$, and $F(1)=(1+b)^{-(b+1)}$, $\bar{H}(1,0)=(1+b)^{-(b+1)}:=h_0$.
Hence, the period function takes the form
\begin{equation}\label{16}
T(h)=\int_{\gamma_h}\frac{1}{z(2z+b-1)u}dz,
\end{equation}
here $h\in(h_0,h_s), \ \ h=\bar{H}(z,u)$, $\gamma_h\subset\{(z,u)| \bar{H}(z,u)=h\}$. We also note that there are two invariant lines $z=0$ and $z=\frac{1-b}{2}$ (see Figure \ref{f1}).

\subsection{The reversible Lotka-Volterra systems with complex invariant lines}

For the case: $b\in(-1,0)\cup(0,\frac{1}{3})$ ($c=0$), the corresponding form of the reversible  Lotka-Volterra given by Iliev \cite{Iliev} is as follows:
\begin{equation}\label{lvb}
\left\{\begin{aligned}
  &\dot{x}=y+(1+b)(x^2-y^2),\\
  &\dot{y}=-x+2(1-b)xy.
     \end{aligned}
  \right.
\end{equation}
There are two complex invariant lines
$$
f_+(x,y)=\sqrt{\frac{3b-1}{1+b}}ix-y+\frac{1}{b+1}=0,
$$

$$
f_-(x,y)=-\sqrt{\frac{3b-1}{1+b}}ix-y+\frac{1}{b+1}=0,
$$
and one real invariant line $1-2(1-b)y=0$.

By the change $z=1-(b+1)y$, $u=\frac{x}{1-(b+1)y}$, the systems \eqref{LV} takes the form
\begin{equation}\label{lv3}
\left\{\begin{aligned}
  &\dot{z}=(1-b)z\big(2z+\frac{3b-1}{1-b}\big)u,\\
  &\dot{u}=\frac{1}{b+1}(1-z)\big((b+1)(1-3b)u^2+1\big).
     \end{aligned}
  \right.
\end{equation}
Moreover, the first integral of the systems \eqref{lv3} is
\begin{equation}\label{first3}
H(z,u)=F_1(z)+F_2(u),
\end{equation}
where
$$F_1(z)=2\ln(z)-\frac{b+1}{1-b}\ln(2z+\frac{3b-1}{1-b}), $$

$$
F_2(u)=\ln((b+1)(1-3b)u^2+1).
$$
Transform the first integral into the following form
\begin{equation}\label{nH2}
\bar{H}(z,u)=F(z)+F(z)\cdot G(u),
\end{equation}
where
$$F(z)=\exp^{F_1(z)}=z^2\big(2z+\frac{(3b-1)}{(1-b)}\big)^{-\frac{b+1}{1-b}},$$
and
$$
G(u)=\exp^{F_2(u)}-1=(b+1)(1-3b)u^2.
$$
Similarly, the period function is as follows
$$
T(h)=\frac{1}{(1-b)z\big(2z+\frac{(3b-1)}{1-b}\big)u}dz,
$$
where $h\in(h_0,h_s), \ \ h=\bar{H}(z,u)$, $\gamma_h\subset\{(z,u)| \bar{H}(z,u)=h\}$ and the center is $(1,0)$.

\begin{figure}[htb]
\centering
\begin{tikzpicture}[global scale=0.8]
\draw [->] (-1,0)--(6,0)node[below]{$z$};
\draw [->] (0,-3)--(0,3)node[above]{$u$};
\draw (0.4,-3)->(0.4,3);
\draw (0.4,3)node[right]{$z=\frac{1-3b}{2(1-b)}$};
\draw (2.8,0)ellipse [x radius=1, y radius=0.5];
\draw (2.8,0)ellipse [x radius=1.5, y radius=1];
\draw (2.8,0)ellipse [x radius=2, y radius=1.5];
\draw [->] (2.8,0.5)--(2.81,0.5);
\draw [->] (2.8,1)--(2.81,1);
\draw [->] (2.8,1.5)--(2.81,1.5);
\fill[black] (2.8,0)circle(0.05);
\draw (-0.1,-0.2)node{$0$};
\draw (2.8,0)node[below]{$\big(1,0\big)$};
\draw(2.7,0.3)node[above right]{$\gamma_{h}$};
\end{tikzpicture}
\caption{\tiny{Diagram of the period annulus of the center $(1,0)$, where $\gamma_h$ is a periodic orbit surrounding the center for $b\in(-1,0)\cup(0,\frac{1}{3})$.}}
\label{f2}
\end{figure}
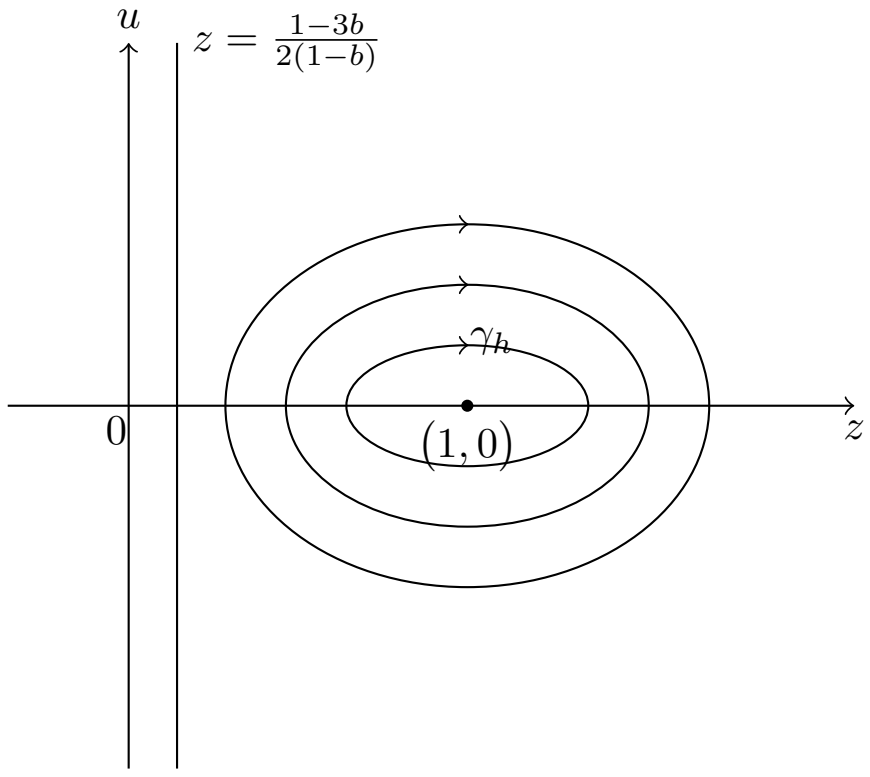

For $b\in(-1,0)\cup(0,\frac{1}{3})$, we get that the invariant line $z=\frac{1-3b}{2(1-b)}>0$ (see Figure \ref{f2}). We also note that there are two invariant lines $z=0$ and $z=\frac{1-3b}{2(1-b)}$. In addition, it is easy ti check that $G(0)=G'(0)=0$, $G''(0)>0$, $F'(z)>0$ for $z\in(1,+\infty)$, $F'(z)<0$ for $z\in(\frac{1-3b}{2(1-b)},1)$,
and $F(1)=(\frac{1+b}{1-b})^{-\frac{b+1}{1-b}}$, $\bar{H}(1,0)=(1+b)^{-\frac{b+1}{1-b}}:=h_0$.

\section{A new criteria}\label{sect-3}
In this section, to derive the monotonicity of the period function of generalized Lotka-Volterra systems with complex invariant lines \eqref{lv2} with the first integral of the form of \eqref{nH}, we need to extend the new criterion based on \cite{Long22,Jordi}.

For the period function of the non-degenerate center of systems (\ref{LV}), the subcase of $Q_2$: $\{(b,c)|(b-1)(b+1)\bar{\vartriangle}=0 \}$ has been settled by J. Villadelprat in \cite{Jordi 1}. Moreover, the monotonicity of the period function of quadratic generalized Lotka-Volterra Systems without complex invariant lines (i.e., $Q_2$) has been proved in \cite{Long22}. Currently, only the case $Q_1$ remains unproved. In paper \cite{Long22}, they proposed the following criterion with the first integral $\widehat{H}(x,y)=F_1(x)+F_2(y)$  for the case $Q_2$.

\begin{theorem}\label{thl}{\rm(see \cite{Long22})}
Assume that the center $(x_0,y_0)$ is non-degenerate, and the following two hypotheses hold:
\begin{itemize}
  \item [{\rm($\bar{H}1$)}] $\mathcal{P}_{\sigma_1}\Big(\big(\frac{F_1g}{F'_1}\big)'-\frac{1}{2}g\Big)(x)\mathcal{P}_{\sigma_2}\big(\frac{F'_2}{l}\big)(y)>0$ (resp. $<0$) for all $x\in(x_0,e^+_1)$, $y\in(y_0,e^+_2)$.
  \item [{\rm($\bar{H}2$)}] $\mathcal{P}_{\sigma_1}\big(g\big)(x)\mathcal{P}_{\sigma_2}\Big(\big(\frac{F_2}{l}\big)'-\frac{1}{2}\frac{F'_2}{l}\Big)(y)>0$ (resp. $<0$) for all $x\in(x_0,e^+_1)$, $y\in(y_0,e^+_2)$.
\end{itemize}
Then the period function \eqref{general} of the systems \eqref{LV} without complex invariant lines is monotonous increasing (resp. decreasing).
\end{theorem}

For the generic Lotka-Volterra systems with complex invariant lines \eqref{lv2}, as shown above, the first integral has a separable form, namely $\widehat{H}(z,u)=F_1(z)+F_2(u)$.
When applying the above Theorem \ref{thl} to study the monotonicity of the period function \eqref{16} in the case $\triangle=1-b^2-c^2>0$ ($c\neq0$), we find that the condition ${(\bar{H}2)}$ does not have a fixed sign. Thus, this method fails in this setting. Motivated by this limitation, we develop a new criterion to investigate the monotonicity of the period function in case $Q_1$.

\tikzset{
   flow/.style =
   {decoration = {markings, mark=at position #1 with {\arrow{>}}},
    postaction = {decorate}
   }}

\captionsetup{font={scriptsize}}

\tikzset{global scale/.style={
    scale=#1,
    every node/.append style={scale=#1}
  }
}

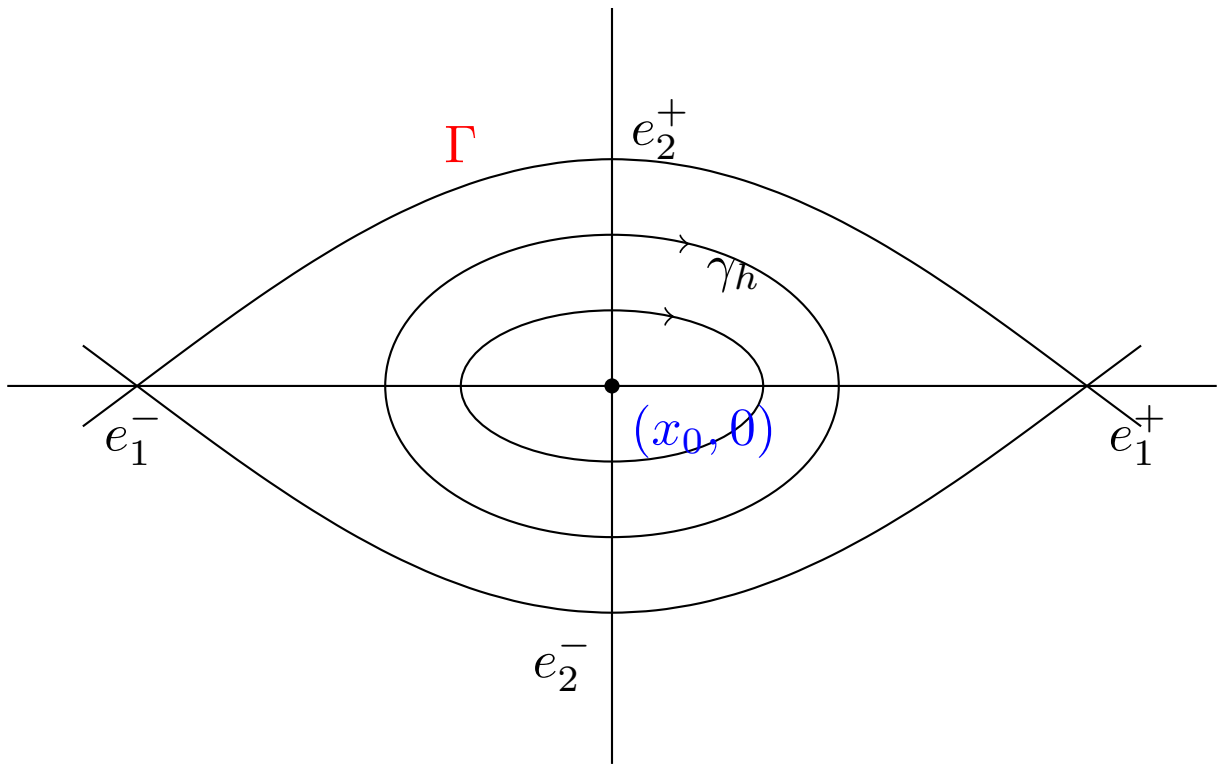
\begin{figure}[htb]
\centering
\begin{tikzpicture}[global scale=1]
\fill[black](0,0)circle(0.05);
\draw (-4,0)--(4,0);
\draw (0,-2.5)--(0,2.5);
\draw[domain=-3.5:3.5,smooth] plot(\x,{1.5*cos(0.5*\x r)});
\draw[domain=-3.5:3.5,smooth] plot(\x,{-1.5*cos(0.5*\x r)});
\draw (0,0)ellipse [x radius=1, y radius=0.5];
\draw (0,0)ellipse [x radius=1.5, y radius=1];
\draw [->] (0.4,0.46)--(0.41,0.46);
\draw [->] (0.5,0.94)--(0.51,0.94);
\draw(0,0)node[blue,below right]{$(x_0,0)$};
\draw(-3.16,0)node[below]{$e^-_1$};
\draw(3.16,0)node[below right]{$e^+_1$};
\draw(0,-1.5)node[below left]{$e^-_2$};
\draw(0,1.7)node[right]{$e^+_2$};
\draw (-1,1.6)node[red]{$\Gamma$};
\draw(0.5,0.5)node[above right]{$\gamma_h$};
\end{tikzpicture}
\caption{Diagram of a periodic solution surrounding the center $(x_0,0)$}
\label{fig1}
\end{figure}

For the systems \eqref{lv2} that possess the first integral of the form
$$
H(x,y)=F(x)(1+G(y))-F(x_0),
$$
and  possess the period function of the form
$$
T(h)=\int_{\gamma_h}\frac{g(x)}{y}dx,
$$
where $g(x)$ is an analytic function for $I_1$. Suppose that $(x_0,0)$ is a center in a system with a period annulus surrounded by $\Gamma$, which meets the two lines parallel to the axes at $ e^+_1$, $ e^+_2$, $e^-_1$, $e^-_2$, respectively. See Figure \ref{fig1} for the diagram, where $\gamma_h$ is a periodic orbit surrounding the center $(x_0,0)$. Moreover, assume that $H(x_0,0)=0$ and $\gamma_h\subset\{(x,y)| \ H(x,y)=h, \ h\in(0,h_s)\}$. For notational simplicity, let $a:=F(x_0)$. In addition, assume that $a>0$.

Moreover, we assume that $F(x)>0$ for $I_1$, and $(x-x_0)F'(x)>0$ for all $x\in I_1\backslash\{x_0\}$, $yG'(y)>0$ for all $y\in I_2\backslash\{0\} $ (here $I_i=(e^-_i,e^+_i)$). Meanwhile, $x_0$ is supposed to be a zero of $(F(x)-F(x_0))$ of even multiplicity $k_1$, and $0$ is supposed to be a zero of $G(y)$ of even multiplicity $k_2$. Then based on the form of the first integral, there is an analytic involution $\sigma_i$ on $I_i$ ($i=1,2$) by means of the relation $F(t)=F(\sigma_1(t))$  for all $t\in I_1$, and  $G(t)=G(\sigma_2(t))$  for all $t\in I_2$.

Before presenting the new criterion, we first introduce some definitions and lemmas below to facilitate the proof of the subsequent theorems.

\begin{definition}\label{de}
Fix a function $f$ and let $\sigma$ be an analytic involution. Then the $\sigma$-even part of $f$ is defined by
$$
\mathcal{P}_{\sigma}(f)(x):=\frac{f(x)-f(\sigma(x))\sigma'(x)}{2}.
$$
We say that $f$ is $\sigma$-even if $\mathcal{P}_{\sigma}(f)=f$.
\end{definition}

\begin{lemma}\label{le-1}
If $R(x)$ and $S(y)$ are analytic functions on $I_1$ and $I_2$, respectively, then
$$
\frac{d}{dh}\int_{\gamma_h}R(x)S(y)dx=\int_{\gamma_h}R(x)\frac{S'(y)}{F(x)G'(y)}dx,
$$
and
$$
\frac{d}{dh}\int_{\gamma_h}R(x)S(y)dy
=-\int_{\gamma_h}\frac{R'(x)}{F(x)}\cdot\frac{S(y)}{G'(y)}dx.
$$
\end{lemma}

\begin{proof}
For $\int_{\gamma_h}R(x)S(y)dx$, taking derivative with respect to $h$ on both sides of the above equality, we have
\begin{equation*}
\frac{d}{dh}\int_{\gamma_h}R(x)S(y)dx=\int_{\gamma_h}R(x)S'(y)\cdot\frac{\partial y}{\partial h}dx=\int_{\gamma_h}R(x)\frac{S'(y)}{F(x)G'(y)}dx,
\end{equation*}
thanks to $F(x)(1+G(y))-a=h$. Similarly, it is clear to prove that
\begin{align*}
\frac{d}{dh}\int_{\gamma_h}R(x)S(y)dy&=\int_{\gamma_h}R'(x)\cdot\frac{\partial x}{\partial h}S(y)dy=\int_{\gamma_h}\frac{R'(x)}{F'(x)(1+G(y))}S(y)dy\\
=&-\int_{\gamma_h}\frac{R'(x)}{F(x)}\cdot\frac{S(y)}{G'(y)}dx,
\end{align*}
due to  $\frac{1}{F(x)G'(y)}dx=-\frac{1}{F'(x)(1+G(y))}dy$. This completes the proof of Lemma \ref{le-1}. For a more detailed proof, see Lemma 2.2 in \cite{Jordi}.
\end{proof}

\begin{lemma}\label{le-2}
Let $L(x)$ be analytic function on $I_1$, then
\begin{equation}
\begin{split}
&\frac{1}{h+a}\int_{\gamma_h}\Big(L'(x)-\frac{L(x)F'(x)}{2F(x)}\Big)\frac{G(y)}{y}dx\\
=&\int_{\gamma_h}\frac{L(x)F'(x)}{F^2(x)}\Big(\big(\frac{G(y)}{y}\big)'-\frac{1}{2y}\Big)dx
+\frac{1}{h+a}\int_{\gamma_h}\frac{L(x)F'(x)}{F(x)}\frac{1}{2y}dx.
\end{split}
\end{equation}
\end{lemma}

\begin{proof}
For $\frac{1}{h}\int_{\gamma_h}L'(x)\frac{G(y)}{y}dx$, we obtain
\begin{equation}
\begin{split}
&\frac{1}{h+a}\int_{\gamma_h}L'(x)\frac{G(y)}{y}dx
=-\frac{1}{h+a}\int_{\gamma_h}L(x)\left(\frac{G(y)}{y}\right)'dy\\
&=\int_{\gamma_h}\frac{1}{F(x)(1+G(y))}L(x)\left(\frac{G(y)}{y}\right)'
\frac{F'(x)(1+G(y))}{F(x)G'(y)}dx\\
&=\int_{\gamma_h}\frac{L(x)F'(x)}{F^2(x)}\left(\frac{G(y)}{y}\right)'
\frac{1}{G'(y)}dx\\
&=\int_{\gamma_h}\frac{L(x)F'(x)}{F^2(x)}
\left(\Big(\frac{G(y)}{y}\Big)'\frac{1}{G'(y)}-\frac{1}{2y}\right)dx
+\int_{\gamma_h}\frac{L(x)F'(x)}{F^2(z)}\frac{1}{2y}dx\\
&\triangleq \bar{K}_1(h)+\bar{K}_2(h),
\end{split}
\end{equation}
due to $F'(x)(1+G(y))dx+F(x)G'(y)dy=0$, where
$$
\bar{K}_1(h)=\int_{\gamma_h}\frac{L(x)F'(x)}{F^2(x)}
\left(\Big(\frac{G(y)}{y}\Big)'\frac{1}{G'(y)}-\frac{1}{2y}\right)dx,
$$
and
$$
\bar{K}_2(h)=\int_{\gamma_h}\frac{L(x)F'(x)}{F^2(z)}\frac{1}{2y}dx
$$

In particular, for $\bar{K}_2(h)$, it is easy to check that
\begin{align*}
\bar{K}_2(h)&=\int_{\gamma_h}\frac{L(x)F'(x)}{F^2(z)}\frac{1}{2y}dx
=\frac{1}{h+a}\int_{\gamma_h}\Big(F(x)+F(x)G(y)\Big)\frac{LF'}{F^2}(x)\frac{1}{2y}dx\\
&=\frac{1}{h+a}\int_{\gamma_h}\frac{LF'}{F}(x)\frac{1}{2y}dx
+\frac{1}{h+a}\int_{\gamma_h}\frac{LF'}{2F}(x)\frac{G(y)}{y}dx\\
&\triangleq \tilde{K}_1(h)+\tilde{K}_2(h).
\end{align*}
where
$$
\tilde{K}_1(h)=\frac{1}{h+a}\int_{\gamma_h}\frac{LF'}{F}(x)\frac{1}{2y}dx,
$$
and
$$
\tilde{K}_2(h)=\frac{1}{h+a}\int_{\gamma_h}\frac{LF'}{2F}(x)\frac{G(y)}{y}dx.
$$
It follows that
$$
\frac{1}{h+a}\int_{\gamma_h}L'(x)\frac{G(y)}{y}dx=\bar{K}_1(h)+\tilde{K}_1(h)+\tilde{K}_2(h).
$$
That is
\begin{align*}
&\frac{1}{h+a}\int_{\gamma_h}\Big(L'(x)-\frac{L(x)F'(x)}{2F(x)}\Big)\frac{G(y)}{y}dx
=\bar{K}_1(h)+\tilde{K}_1(h)\\
=&\int_{\gamma_h}\frac{L(x)F'(x)}{F^2(x)}
\left(\Big(\frac{G(y)}{y}\Big)'\frac{1}{G'(y)}-\frac{1}{2y}\right)dx
+\frac{1}{h+a}\int_{\gamma_h}\frac{L(x)F'(x)}{F(x)}\frac{1}{2y}dx.
\end{align*}
This completes the proof.
\end{proof}

To consider the monotonicity of the period function given in \eqref{general}, we propose a new criterion as follows, and this result will be used to prove the main results in the next section.

\begin{theorem}\label{th-3-1}
Assume that the center is non-degenerate and let $\bar{L}(x)=\frac{2F(\bar{L}'-gF)}{F'}(x)$ be an analytic and define $Q(x)=\Big(\frac{g(F-a)F}{F'}\Big)'(x)
-\frac{g(x)F(x)}{2}-\frac{\bar{L}(x)F'(x)}{4F(x)}$. Suppose that the following two hypotheses hold:
\begin{itemize}
  \item [{\rm(H1)}] $\mathcal{P}_{\sigma_1}\big(Q\big)(x)\mathcal{P}_{\sigma_2}\big( \frac{G'}{y}\big)(y)\geq0$ (resp. $\leq0$) for all $x\in(x_0,e^+_1)$, $y\in(0,e^+_2)$.
  \item [{\rm(H2)}] $\mathcal{P}_{\sigma_1}\left(g-\frac{\bar{L}F'}{2F^2}\right)(x)
\mathcal{P}_{\sigma_2}\left(\Big(\frac{G}{y}\Big)'
-\frac{G'}{2y}\right)(y)\geq0$ (resp. $\leq0$) for all $x\in(x_0,e^+_1)$, $y\in(0,e^+_2)$,
\end{itemize}
and at least one term ({\rm(H1)} or {\rm(H2)}) is strictly positive (resp. negative) for all $x\in(x_0,e^+_1)$, $y\in(0,e^+_2)$.
Then the period function \eqref{general} of the systems \eqref{LV} is monotonous increasing (resp. decreasing).
\end{theorem}

\begin{proof}
According to the first integral $H(x,y)=F(x)+F(x)\cdot G(y)-a$ for all $(x,y)\in\gamma_h$, it follows that
\begin{equation}
hT(h)=\int_{\gamma_h}\frac{(F(x)-a)g(x)}{y}dx
+\int_{\gamma_h}F(x)g(x)
\frac{G(y)}{y} dx.
\end{equation}
By means of $F'(x)(1+G(y))dx+F(x)G'(y)dy=0$, we have
\begin{equation}
hT(h)=\int_{\gamma_h}-\frac{g(x)(F(x)-a)F(x)}{F'(x)}\frac{G'(y)}{y(1+G(y))}dy
+\int_{\gamma_h}F(x)g(x)
\frac{G(y)}{y} dx.
\end{equation}
Using the Lemma \ref{le-1}, it follows that
\begin{equation}
\begin{split}
&hT'(h)\\
=&\int_{\gamma_h}\Big(\frac{g(F-a)F}{F'}\Big)'(x)\frac{1}{F(x)y(1+G(y))}-\frac{g(x)}{2y}dx
+\int_{\gamma_h}g(x)(\frac{G(y)}{y})'\frac{1}{G'(y)}-\frac{g(x)}{2y}dx\\
=&\frac{1}{h+a}\int_{\gamma_h}\Big(\frac{g(F-a)F}{F'}\Big)'(x)\frac{1}{y}
-g(x)F(x)\frac{(1+G(y))}{2y}dx\\
&+\int_{\gamma_h}g(x)\left((\frac{G(y)}{y})'\frac{1}{G'(y)}-\frac{1}{2y}\right)dx\\
=&\frac{1}{h+a}\int_{\gamma_h}\left(\Big(\frac{g(F-a)F}{F'}\Big)'(x)
-\frac{g(x)F(x)}{2}(x)\right)\frac{1}{y}dx
-\frac{1}{2(h+a)}\int_{\gamma_h}g(x)F(x)\frac{G(y)}{y}dx\\
&+\int_{\gamma_h}g(x)\left((\frac{G(y)}{y})'\frac{1}{G'(y)}-\frac{1}{2y}\right)dx\\
\triangleq& I_1(h)+I_2(h)+I_3(h),
\end{split}
\end{equation}
where
$$
I_1(h)=\frac{1}{h+a}\int_{\gamma_h}\left(\Big(\frac{g(F-a)F}{F'}\Big)'(x)
-\frac{g(x)F(x)}{2}\right)\frac{1}{y}dx,
$$

$$
I_2(h)=-\frac{1}{2(h+a)}\int_{\gamma_h}g(x)F(x)\frac{G(y)}{y}dx,
$$
and
$$
I_3(h)=\int_{\gamma_h}g(x)\left((\frac{G(y)}{y})'\frac{1}{G'(y)}-\frac{1}{2y}\right)dx.
$$

For $I_2(h)$, using the fact that $\bar{L}(x)=\frac{2F(\bar{L}'-gF)}{F'}(x)$, we have
$$
I_2(h)=-\frac{1}{2(h+a)}\int_{\gamma_h}\Big(\bar{L}'(x)-\frac{\bar{L}(x)F'(x)}{2F(x)}\Big)
\frac{G(y)}{y}dx,
$$
According to the Lemma \ref{le-2}, we can get that
\begin{equation*}
I_2(h)
=\int_{\gamma_h}-\frac{\bar{L}F'}{2F^2}(x)
\left(\Big(\frac{G(y)}{y}\Big)'\frac{1}{G'(y)}-\frac{1}{2y}\right)dx
-\frac{1}{h+a}\int_{\gamma_h}\frac{\bar{L}F'}{4F}(x)\frac{1}{y}dx
\end{equation*}
Hence, we obtain
\begin{equation}
\begin{split}
&hT'(h)=I_1(h)+I_2(h)+I_3(h)\\
&=\frac{1}{h+a}\int_{\gamma_h}\left(\Big(\frac{g(F-a)F}{F'}\Big)'(x)
-\frac{g(x)F(x)}{2}-\frac{\bar{L}(x)F'(x)}{4F(x)}\right)\frac{1}{y}dx\\
&+\int_{\gamma_h}\left(g(x)-\frac{\bar{L}(x)F'(x)}{2F^2(x)}\right)
\left(\Big(\frac{G(y)}{y}\Big)'\frac{1}{G'(y)}-\frac{1}{2y}\right)dx\\
&\triangleq \tilde{I}_1(h)+\tilde{I}_2(h).
\end{split}
\end{equation}
where
$$
\tilde{I}_1(h)=\frac{1}{h+a}\int_{\gamma_h}\left(\Big(\frac{g(F-a)F}{F'}\Big)'(x)
-\frac{g(x)F(x)}{2}-\frac{\bar{L}(x)F'(x)}{4F(x)}\right)\frac{1}{y}dx,
$$
and
$$
\tilde{I}_2(h)=\int_{\gamma_h}\left(g(x)-\frac{\bar{L}(x)F'(x)}{2F^2(x)}\right)
\left(\Big(\frac{G(y)}{y}\Big)'\frac{1}{G'(y)}-\frac{1}{2y}\right)dx.
$$

\begin{figure}[htb]
\centering
\begin{tikzpicture}[global scale=1]
\fill[black](0,0)circle(0.05);
\draw (-2,0)--(2,0);
\draw (0,-1.5)--(0,1.5);
\draw (0,0)ellipse [x radius=1.5, y radius=1];
\draw [->] (0.5,0.94)--(0.51,0.94);
\draw(0,0)node[blue,below right]{$(x_0,0)$};
\draw(0.5,0.4)node[above right]{$\gamma_h$};
\draw(0.5,0.8)node[above right]{$\gamma_1$};
\draw(-0.5,0.8)node[above left]{$\gamma_2$};
\draw(-0.5,-0.8)node[below left]{$\gamma_3$};
\draw(0.5,-0.83)node[below right]{$\gamma_4$};
\end{tikzpicture}
\caption{Diagram of oval $\gamma_h$}
\label{fig2}
\end{figure}
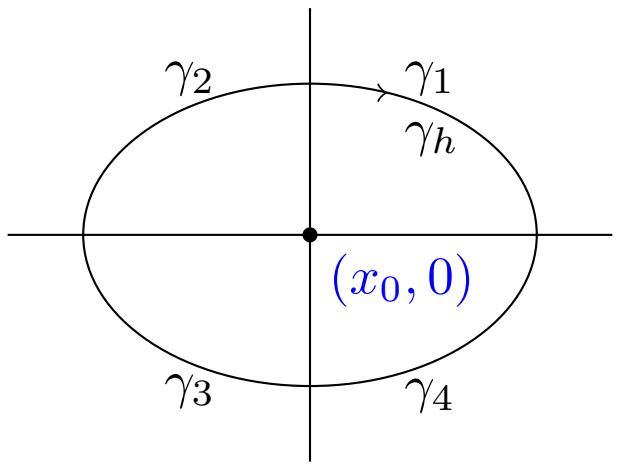

We split the oval $\gamma_h=\gamma_1+\gamma_2+\gamma_3+\gamma_4$, where $\gamma_i$ is the part of $\gamma$ in $i$-th quadrant (see Figure \ref{fig2}). Let $\phi_1(x, y)=(\sigma_1(x), y)$ and $\phi_2(x, y)=(x, \sigma_2(y))$ be analytic diffeomorphisms on $\mathcal{P}$ that
reverse orientation since $\sigma'_1(x)$ and $\sigma_2'(y)$ are negative. By Definition \ref{de} and the fact that $\phi_2(\gamma_3\cup\gamma_4) =\gamma_1\cup\gamma_2$ and $\phi_1(\gamma_2)=\gamma_1 $, for $\tilde{I}_1(h)$, it can easily be shown that
\begin{equation}
\begin{split}
&\tilde{I}_1(h)=\frac{1}{h+a}\int_{\gamma_h}Q(x)\frac{1}{y}dx\\
=&\frac{1}{h+a}\int_{\gamma_1+\gamma_2}Q(x)\frac{1}{G'(y)}\frac{G'(y)}{y}dx
-\int_{\gamma_1+\gamma_2}Q(x)\frac{1}{G'(y)}\frac{G'(\sigma_2(y))\sigma'_2(y)}{\sigma_2(y)}dx\Big)\\
=&\frac{2}{h+a}\int_{\gamma_1+\gamma_2}\frac{1}{G'(y)}Q(x)\mathcal{P}_{\sigma_2}\frac{G'(y)}{y}dx\\
=&\frac{4}{h+a}\int_{\gamma_1}\frac{1}{G'(y)}\mathcal{P}_{\sigma_1}Q(x)\mathcal{P}_{\sigma_2}\frac{G'(y)}{y}dx
\end{split}
\end{equation}
For $\tilde{I}_2(h)$, w also have
\begin{equation}
\begin{split}
&\tilde{I}_2(h)=\int_{\gamma_h}\frac{1}{G'(y)}\left(g(x)-\frac{\bar{L}(x)F'(x)}{2F^2(x)}\right)
\left(\Big(\frac{G(y)}{y}\Big)'\frac{1}{G'(y)}-\frac{1}{2y}\right)G'(y)dx\\
&=2\int_{\gamma_1+\gamma_2}\frac{1}{G'(y)}\left(g(x)-\frac{\bar{L}(x)F'(x)}{2F^2(x)}\right)
\mathcal{P}_{\sigma_2}\left((\Big(\frac{G(y)}{y}\Big)'\frac{1}{G'(y)}-\frac{1}{2y})G'(y)\right)dx\\
&=4\int_{\gamma_1}\frac{1}{G'(y)}\mathcal{P}_{\sigma_1}\left(g(x)-\frac{\bar{L}(x)F'(x)}{2F^2(x)}\right)
\mathcal{P}_{\sigma_2}\left((\Big(\frac{G(y)}{y}\Big)'-\frac{G'(y)}{2y})\right)dx
\end{split}
\end{equation}

Based on the above analysis, along with assumptions $(H1)$ and $(H2)$, and at least one term ({\rm(H1)} or {\rm(H2)}) is strictly positive, we can get that $T'(h)>0$ due to $\frac{1}{G'(y)}$ for $y\in(0,e^+_2)$. Similarly, for the reversed inequalities in $(H1)$ and $(H2)$,  and at least one term ({\rm(H1)} or {\rm(H2)}) is strictly negative, one can also prove that $T'(h)<0$.
\end{proof}

\begin{remark}
In the above case, without loss of generality, we assume that the first integral of the form is $H(x,y)=F(x)(1+G(y))-a$, $H(x_0,0)=0$ and $\gamma_h\subset\{(x,y)| \ H(x,y)=h, \ h\in(0,h_s)\}$, where $(x_0,0)$ is center in a system. In fact, in practical applications, the Hamiltonian value at the center may not be zero; we only need to subtract the corresponding constant value from $H(x,y)$. Thus, we can obtain a new first integral $\bar{H}(x,y):=H(x,y)-H(x_0,0)$ that satisfies the assumptions in Theorem \ref{th-3-1} above.
\end{remark}

\section{The proof of the main result}\label{sect-4}
In this section, we will prove the main results under four cases: (i) $0<b<1$, $c\in(-1,0)\cup(0,1)$; (ii)$-1<b<0$, $c\in(-1,0)\cup(0,1)$; (iii) $-1<b<0$, $c=0$ and (iv) $0<b<\frac{1}{3}$, $c=0$. Applying Theorem \ref{th-3-1} proposed in Section \ref{sect-3}, we prove separately that, for cases (i)-(iv), the period function of the center of the generalized Lotka-Volterra systems \eqref{LV} is monotonically increasing. In particular, for $b=0, c\in(-1,0)\cup(0,1)$, the proof is straightforward, so we explained it directly in a Remark \ref{re4-1}.

\subsection{The proof of cases (i)-(ii)}
$\newline$

Consider the generic Lotka-Volterra systems with complex invariant lines \eqref{lv2}, we know that the first integral
$$
H(z,u)=F(z)+F(z)\cdot G(u),
$$
the period function
$$
T(h)=\int_{\gamma_h}\frac{1}{z(2z+b-1)u}dz
$$
and the center is $(1,0)$, where
$$
F(z)=z^2\big(2z+b-1\big)^{-(b+1)}
$$

$$
G(u)=\exp^{F_2(u)}-1,
$$

$$
F_2(u)=\ln(u^2-b^2u^2+2cu+1)
-\frac{2c}{\sqrt{\vartriangle}}
\Big(\arctan(\frac{(1-b^2)u+c}{\sqrt{\vartriangle}})-\arctan(\frac{c}
{\sqrt{\vartriangle}})\Big),
$$
and $g(z)=\frac{1}{z(2z+b-1)}$. Without loss of generality, let
$$
\bar{H}(z,u)=H(z,u)-F(1)=F(z)-(b+1)^{-b-1}+F(z)G(u)=\bar{h},
$$
then we have $\bar{H}(1,0)=0$ and $h\in(0,h_s)$. Thus, the first integral of system \eqref{lv2} is
$$
\bar{H}(z,u)=F(z)-\bar{a}+F(z)G(u)
$$
where $\bar{a}=(b+1)^{-b-1}>0$. According to Theorem \ref{th-3-1},
we need to check that
$$
\mathcal{P}_{\sigma_1}Q(z)\mathcal{P}_{\sigma_2}\frac{G'(u)}{u}>0,
$$
and
$$
\mathcal{P}_{\sigma_1}\left(g(z)-\frac{\bar{L}(z)F'(z)}{2F^2(z)}\right)
\mathcal{P}_{\sigma_2}\left((\Big(\frac{G(u)}{u}\Big)'
\frac{1}{G'(u)}-\frac{1}{2u})G'(u)\right)>0.
$$

\begin{proof}[The proof of case (i)]
According to Theorem \ref{th-3-1}, let $\bar{L}(x)=-\frac{1}{b+1}z(2z+b-1)^{-(b+1)}$. We only need to verify $(H1)$ and $(H2)$.

$\bullet$ First, we verify the condition $(H1)$, that is $\mathcal{P}_{\sigma_1}Q(z)\mathcal{P}_{\sigma_2}\frac{G'(u)}{u}>0$ for $z\in(1,+\infty)$ and $u\in(0,+\infty)$.

It is easy to check that
\begin{equation}
\mathcal{P}_{\sigma_2}\frac{G'(u)}{u}=\frac{1}{2}\left(\frac{G'(u)}{u}
-\frac{G'(\sigma_2(u))}{\sigma_2(u)}\sigma'_2(u)\right)>0,
\end{equation}
where
$G'(u)=\exp^{F_2(u)}F'_2(u)>0$ for $u>0$,
$G'(\sigma_2(u))=\exp^{F_2(\sigma_2(u))}F'_2(\sigma_2(u))<0$ for $\sigma_2(u)<0$,
and $\sigma'_2(u)=\frac{G'(u)}{G'(\sigma_2(u))}<0$.

In addition, we have
$$
\mathcal{P}_{\sigma_1}Q(z)=\frac{Q(z)-Q(\sigma_1(z))\sigma'_1(z)}{2}
=\frac{F'(z)}{2}\big(\frac{Q(z)}{F'(z)}-\frac{Q(\sigma_1(z))}{F'(\sigma_1(z))}\big).
$$
Since $F'(z)>0$ for $z\in(1,+\infty)$, if we can prove that
$$
\frac{Q}{F'}(z)-\frac{Q}{F'}(\sigma_1(z))>0,
$$
for $z\in(1,+\infty)$ and $\sigma_1(z)\in(\frac{1-b}{2},1)$, then it immediately follows that $\mathcal{P}_{\sigma_1}Q(z)>0$ for $z\in(1,+\infty)$.

Let
$R(z):=\frac{Q}{F'}(z)$, we need to prove that $R(z)-R(\sigma_1(z))>0$ for $z\in(1,+\infty)$ and $\sigma_1(z)\in(\frac{1-b}{2},1)$. It is easy to show that
\begin{align}\label{R}
R(z)&=-\frac{(2z+b-1)(2bz^2-2bz+b+2z-1)-(2z+b-1)^{b+2}(b+1)^{-b}}{4(b+1)(b-1)^2 z(z-1)^3}\\
&\triangleq-\frac{A(z)}{4(b+1)(b-1)^2 z(z-1)^3},
\end{align}
where
$$
A(z)=(2z+b-1)(2bz^2-2bz+b+2z-1)-(2z+b-1)^{b+2}(b+1)^{-b}.
$$
Expanding the function $R(z)$ near $z=1$, we can get that
$$
R(z)=\frac{b}{3(b^2-1)}-\frac{b^2}{6(b-1)(b+1)^2}(z-1)+O((z-1)^2)
$$
It follows that  $R(z)$ is strictly monotonically increasing near $z=1$. That is
$$
R(z)-R(\sigma_1(z))>0
$$
near $z=1$.

For simplicity of notation, let $M(z):=R(z)-R(\sigma_1(z))$, it follows that $M(z)>0$ near $z=1$ and $M(z)$ is continuous on $[1,+\infty)$ and differentiable in $(1,+\infty)$. We assert that $M(z)>0$ for $z>1$. If the assertion was false then there must exist $z_*\in(1,+\infty)$ such that $M(z_*)\leq0$. Since $M(z)$ is positive near $z=1$, by continuity it follows that if the first zero of $M(z)$ is $z_1>1$, then $M'(z_1)\leq0$.

Since $z_1>1$ is the first zero of $M(z)$, we have
$M(z_1)=0$ and $M(z)>0$ for $z\in(1,z_1)$. It follows that
\begin{equation}\label{M}
M'(z=z_1)\leq0.
\end{equation}
This means that a contradiction between $M'(z=z_1)>0$
and \eqref{M} would establish $M(z)>0$ for $z>1$. Hence, we now proceed to prove that $M'(z=z_1)>0$.

For $M(z)$, differentiating $M(z)$ with respect to $z$ yields
\begin{equation}\label{M1}
M'(z)=R'(z)-R'(\sigma_1(z))\frac{F'(z)}{F'(\sigma_1(z))}.
\end{equation}
Let $\sigma_1(z):=\nu$, it is easy to show that
$$
M(z_1)=R(z_1)-R(\nu_1)=0,
$$
where $\nu_1=\sigma_1(z_1)$ and $z_1$ is the first zero of $M(z)$ and $\frac{1-b}{2}<\nu_1<1$.

For $\frac{F'(z)}{F'(\sigma_1(z))}$, we can get that
\begin{equation}\label{z1}
\frac{F'(z)}{F'(\nu)}=\frac{\nu(2\nu+b-1)(z-1)}{z(2z+b-1)(\nu-1)},
\end{equation}
due to $F(z)=F(\nu)$ and $\frac{F'(z)}{F(z)}=\frac{2(1-b)(z-1)}{z(2z+b-1)}$.
And for $R(z)$, we obtain
$$
R'(z)=\frac{2(b-2)z^2+(2-6b)z+b-1}{z(z-1)(2z+b-1)}R(z)-\frac{b}{(1-b)(1+b)z(z-1)}.
$$
Consequently, If we can show that $R'(z_1)-R'(\nu_1)\frac{F'(z_1)}{F'(\nu_1)}>0$, then it follows that $M'(z=z_1)>0$.

Using \eqref{z1} and $R(z_1)=R(\nu_1)$, we have
\begin{align*}
R'(z_1)&-R'(\nu_1)\frac{F'(z_1)}{F'(\nu_1)}=\frac{z_1-1}{z_1(2z_1+b-1)}\cdot\\
&\Big(\big(-3(b+1)\big(\frac{1}{(z_1-1)^2}-\frac{1}{(\nu_1-1)^2}\big)-2(b+3)
\big(\frac{1}{z_1-1}-\frac{1}{\nu_1-1}\big)\big)R(z_1)\\
&-\frac{b}{(1-b)(1+b)}
\big((1+b)\big(\frac{1}{(z_1-1)^2}-\frac{1}{(\nu_1-1)^2}\big)
+2\big(\frac{1}{z_1-1}-\frac{1}{\nu_1-1}\big)\big)\Big).
\end{align*}
Let $\upsilon:=\frac{1}{z_1-1}>0$ and $\omega:=\frac{1}{1-\nu_1}>0$, we obtain
\begin{align*}
R'&(z_1)-R'(\nu_1)\frac{F'(z_1)}{F'(\nu_1)}
=\frac{(z_1-1)(\upsilon+\omega)}{z_1(2z_1+b-1)}\cdot\\
&\Big(\big(3(1+b)(\omega-\upsilon)-2(b+3)\big)R(z_1)
+\frac{b}{(1-b)(1+b)}\big((1+b)(\omega-\upsilon)-2\big)\Big)
\end{align*}
If
\begin{equation}\label{R1}
\big(3(1+b)(\omega-\upsilon)-2(b+3)\big)R(z_1)>0
\end{equation}
and
\begin{equation}\label{R2}
\frac{b}{(1-b)(1+b)}\big((1+b)(\omega-\upsilon)-2\big)>0,
\end{equation}
then we have
$$
R'(z_1)-R'(\nu_1)\frac{F'(z_1)}{F'(\nu_1)}>0
$$
thanks to $\frac{(z_1-1)(\upsilon+\omega)}{z_1(2z_1+b-1)}>0$ for $z_1>1$ and $\frac{1-b}{2}<\nu_1<1$.
It is apparent from
$$\frac{2}{1+b}<\omega-\upsilon<\frac{2(3+b)}{3(1+b)}, \ \ R(z_1)<0,$$
that both equations
\eqref{R1} and \eqref{R2} hold.
For the proof of
\begin{equation}\label{r1}
\frac{2}{1+b}<\omega-\upsilon<\frac{2(3+b)}{3(1+b)},
\end{equation}
see Appendix \ref{app1}. And the proof of  $R(z_1)<0$ for $z_1>1$ is given in Appendix \ref{app2}.

As mentioned above, we get  $M'(z=z_1)>0$, $R(z)-R(\sigma_1(z))>0$ and $\mathcal{P}_{\sigma_1}Q(z)$ for $z>1$. Thus we have verified $(H1)$.

$\bullet$ Next, we will verify $(H2)$.

We can first easily verify that
$$
\mathcal{P}_{\sigma_1}\left(g-\frac{\bar{L}F'}{2F^2}\right)(z)
=\frac{\big(g-\frac{\bar{L}F'}{2F^2}\big)(z)-\big(g-\frac{\bar{L}F'}{2F^2}\big)(\sigma_1(z))\sigma'_1(z)}{2}>0.
$$
Because of the fact that the function
$$
(g-\frac{\bar{L}F'}{2F^2})(z)=\frac{1}{z^2(b+1)}>0, \ z\in(1,+\infty)
$$
and
$$(g-\frac{\bar{L}F'}{2F^2})(\sigma_1(z))=\frac{1}{\sigma^2_1(z)(b+1)}>0, \ \ \sigma_1(z)\in(\frac{1-b}{2},1),$$
and $\sigma'_1(z)=\frac{F'(z)}{F'(\sigma_1(z))}<0$.

Furthermore, it is clear to check that
\begin{equation}
\begin{split}
&\mathcal{P}_{\sigma_2}\Big(\big(\frac{G(u)}{u}\big)'\frac{1}{G'(u)}-\frac{1}{2u})G'(u)\\
=&\frac{\Big(\big(\frac{G(u)}{u}\big)'\frac{1}{G'(u)}-\frac{1}{2u}\Big)G'(u)
-\Big(\big(\frac{G(\sigma_2(u))}{\sigma_2(u)}\big)'\frac{1}{G'(\sigma_2(u))}
-\frac{1}{2\sigma_2(u)}\Big)G'(\sigma_2(u))\sigma'_2(u)}{2}\\
=&G'(u)\frac{\Big(\big(\frac{G(u)}{u}\big)'\frac{1}{G'(u)}-\frac{1}{2u}\Big)-\Big(\big(\frac{G(\sigma_2(u))}{\sigma_2(u)}\big)'\frac{1}{G'(\sigma_2(u))}
-\frac{1}{2\sigma_2(u)}\Big)}{2}
\end{split}
\end{equation}
On account of $G'(u)>0$ for $u\in(0,+\infty)$, let
$P(u):=\big(\frac{G(u)}{u}\big)'\frac{1}{G'(u)}-\frac{1}{2u}$,
it is easy to see that
\begin{equation}\label{P}
P(u)=\frac{1}{2(1-b^2)u^3}\left(\frac{l(u)}{G(u)+1}
-2cu-1)\right)
\end{equation}
where $l(u):=1+2cu+u^2-b^2u^2$ and $\lim\limits_{u\to0}P(u)=-\frac{c}{3}$.
If we can prove that $P(u)-P(\sigma_2(u))>0$ for $u\in(0,+\infty)$ and $\sigma_2(u)\in(-\infty,0)$, then it follows that
$\mathcal{P}_{\sigma_2}\Big(\big(\frac{G(u)}{u}\big)'\frac{1}{G'(u)}-\frac{1}{2u})G'(u)>0$.

Therefore, we will now prove that $P(u)-P(\sigma_2(u))>0$ for $u>0$.
In view of the limit of $P(u)$ at zero, we prove $P(u)-P(\sigma_2(u))>0$ below in the two cases $-1<c<0$ and $0<c<1$, respectively.

$\bullet$ For $0<c<1$, noting that $G'(u)>0$ for $u>0$, we have $G(u)>G(-\sigma_2(u))$ for $u>0$, where $u>-\sigma_2(u)>0$. It follows that $G(u)=G(\sigma_2(u))>G(-\sigma_2(u))$ for $\sigma_2(u)<0$.

If $P'(u)>0$ for $u>0$ and $P(\sigma_2(u))<P(-\sigma_2(u))$ for $\sigma_2(u)<0$, then we  can prove that $P(u)>P(-\sigma_2(u))>P(\sigma_2(u))$ for $u>0$ thanks to $u>-\sigma_2(u)>0$.
Thus, our task now is to prove that $P'(u)>0$ for $u>0$ and $P(\sigma_2(u))<P(-\sigma_2(u))$ for $\sigma_2(u)<0$.

The next thing to do in the proof is $P'(u)>0$ for $u>0$.
Differentiating the function $P(u)$ with respect to $u$, we easily obtain
$$
P'(u)=\frac{1}{2(1-b^2)u^4}\Big(\frac{3b^2u^2-3u^2-4cu-3}{\exp^{F_2(u)}}
+4cu+3\Big)\triangleq \frac{1}{2(1-b^2)u^4}\bar{P}(u).
$$
where
$$
\bar{P}(u)=\frac{3b^2u^2-3u^2-4cu-3}{\exp^{F_2(u)}}
+4cu+3.
$$
Clearly, we have
$$
\bar{P}'(u)=\frac{4c(2b^2u^2-2cu-2u^2-1)}{l(u)\exp^{F_2(u)}}+4c,
$$
and
$$
\bar{P}''(u)=\frac{8c(1-b^2)u^2(c+2(1-b^2)u)}{l^2(u)\exp^{F_2(u)}}>0
$$
for $u>0$, where $0<c<1$ and $0<b<1$.
It is easy to show that $\bar{P}'(u=0)=0$, $\bar{P}'(u)>0$ for $u>0$ and
$\bar{P}(u=0)=0$,  $\bar{P}(u)>0$ for $u>0$. It follows that $P'(u)>0$ for $u>0$.

Another step in the proof is $P(\sigma_2(u))<P(-\sigma_2(u))$ for $\sigma_2(u)<0$.
For notational simplicity, let $v=\sigma_2(u)<0$. A routine computation gives rise to the following expression
\begin{equation}\label{P1}
\begin{split}
P(v)-P(-v)=\frac{1}{2(1-b^2)v^3}\left(\frac{l(v)}{G(v)+1}+\frac{l(-v)}{G(-v)+1}-2\right)
\triangleq\frac{1}{2(1-b^2)v^3}S(v)
\end{split}
\end{equation}
where $S(v)=\frac{l(v)}{G(v)+1}+\frac{l(-v)}{G(-v)+1}-2$.
Using the fact that $\frac{1}{2(1-b^2)v^3}<0$ for $v<0$, we next verify that $S(v)>0$ for $v<0$.
Differentiating the function $S(v)$ with respect to $v$, we have
$$
S'(v)=\frac{2c}{G(v)+1}-\frac{2c}{G(-v)+1}
=\frac{2c\big(G(-v)-G(v)\big)}{(G(v)+1)(G(-v)+1)}<0
$$
due to $G(-v)<G(v)$ for $v=\sigma_2(u)<0$.
It follows that $S(v)>0$ for $v<0$ thanks to $S(v=0)=0$. That is $P(\sigma_2(u))<P(-\sigma_2(u))$ for $\sigma_2(u)<0$.

Based on the above argument, we are confident that $P(u)-P(\sigma_2(u))>0$ for $u>0$ with $0<c<1$.

$\bullet$ For $-1<c<0$, applying similar properties and analysis,
we obtain $P(u)-P(\sigma_2(u))>0$ for $u>0$ with $-1<c<0$.

As demonstrated before, it is clear to show that for $\sigma_2(u)<-u<0$,
$$
G(u)=G(\sigma_2(u))>G(-u)
$$
and for $u<0$
$$
P'(u)=\frac{1}{2(1-b^2)u^4}\bar{P}(u).
$$
where
$$
\bar{P}(u)=\frac{3b^2u^2-3u^2-4cu-3}{\exp^{F_2(u)}}
+4cu+3.
$$
Moreover, we can get that
$$
\bar{P}'(u)=\frac{4c(2b^2u^2-2cu-2u^2-1)}{l(u)\exp^{F_2(u)}}+4c,
$$
and
$$
\bar{P}''(u)=\frac{8(1-b^2)cu^2(c+2(1-b^2)u)}{l^2(u)\exp^{F_2(u)}}>0,
$$
for $u<0$.
Since $\bar{P}(0)=\bar{P}'(0)=0$, it follows that $\bar{P}'(u)<0$ for $u<0$. Furthermore, we have $\bar{P}(u)>0$ for $u<0$. It is easy to know that $P'(u)>0$ for $u<0$. That is for $\sigma_2(u)<-u<0$, $P(\sigma_2(u))<P(-u)$. Hence we need to prove that $P(-u)<P(u)$ for $u>0$. Using \eqref{P1}, we obtain
$$
P(u)-P(-u)=\frac{1}{2(1-b^2)u^3}S(u),
$$
where
$$
S(u)=\frac{l(u)}{G(u)+1}+\frac{l(-u)}{G(-u)+1}-2.
$$
In addition, we have
$$
S'(u)=\frac{2c}{G(u)+1}-\frac{2c}{G(-u)+1}
=\frac{2c\big(G(-u)-G(u)\big)}{(G(u)+1)(G(-u)+1)}>0,
$$
and $S(u)>0$ for $u>0$. It follows that $P(u)-P(-u)>0$ for $u>0$. That is $P(u)>P(-u)>P(\sigma_2(u))$ for $u>0$. Thus, we get $P(u)-P(\sigma_2(u))>0$ for $u>0$ with $-1<c<0$. Therefore $(H2)$ holds. The proof is completed.
\end{proof}

\begin{remark}\label{re4-1}
Based on the detailed proof of case (i) above, for $b=0$ and $c\in(-1,0)\cup(0,1)$,
we can also verify
$$
(H1)\ \mathcal{P}_{\sigma_1}Q(x)\mathcal{P}_{\sigma_2}\frac{G'(y)}{y}=0,
$$
and
$$
(H2)\ \mathcal{P}_{\sigma_1}\left(g(x)-\frac{\bar{L}(x)F'(x)}{2F^2(x)}\right)
\mathcal{P}_{\sigma_2}\left((\Big(\frac{G(y)}{y}\Big)'\frac{1}{G'(y)}
-\frac{1}{2y})G'(y)\right)>0.
$$
According to Theorem \ref{Thm 1}, we can get that $T'(h)>0$. It follows that the period function of the generalized Lotka-Volterra systems \eqref{LV} for $b=0$ and $c\in(-1,0)\cup(0,1)$ is monotonous increasing.
\end{remark}

\begin{proof}[The proof of case (ii)]
For $-1<b<0$, We can verify conditions $(H1)$ and $(H2)$ similarly. Our purpose is to verify that
$$
\mathcal{P}_{\sigma_1}Q(z)\mathcal{P}_{\sigma_2}\frac{G'(u)}{u}>0,
$$
and
$$
\mathcal{P}_{\sigma_1}\left(g(z)-\frac{\bar{L}(z)F'(z)}{2F^2(z)}\right)
\mathcal{P}_{\sigma_2}\left((\Big(\frac{G(u)}{u}\Big)'
\frac{1}{G'(u)}-\frac{1}{2u})G'(u)\right)>0,
$$
for $z\in(1,+\infty)$ and $u\in(0,+\infty)$.

Using the analysis of the previous case (i), we can easily obtain
$$
\mathcal{P}_{\sigma_2}\frac{G'(u)}{u}>0,
$$
and
$$
\mathcal{P}_{\sigma_1}\left(g(z)-\frac{\bar{L}(z)F'(z)}{2F^2(z)}\right)>0.
$$

For $\mathcal{P}_{\sigma_1}Q(z)$, in fact, it is still necessary to verify $R(z)-R(\sigma_1(z))>0$, where $R$ is given by \eqref{R}.
It is clear to see that $R(z)$ is strictly monotonically increasing near $z=1$. That is
$$
M(z):=R(z)-R(\sigma_1(z))>0
$$
near $z=1$. Similarly to the previous proof, we can also check $M'(z=z_1)>0$, where
$$
M'(z)=R'(z)-R'(\sigma_1(z))\frac{F'(z)}{F'(\sigma_1(z))}.
$$
Using the fact that
$$
R(z_1)-R(\nu_1)=0,
$$
and
$$
R'(z)=\frac{2(b-2)z^2+(2-6b)z+b-1}{z(z-1)(2z+b-1)}R(z)-\frac{b}{(1-b)(1+b)z(z-1)},
$$
we obtain
\begin{align*}
&M'(z_1)=R'(z_1)-R'(\nu_1)\frac{F'(z_1)}{F'(\nu_1)}
=\frac{(z_1-1)(\upsilon+\omega)}{z_1(2z_1+b-1)}\cdot\\
&\Big(\big(3(1+b)(\omega-\upsilon)-2(b+3)\big)R(z_1)
+\frac{b}{(1-b)(1+b)}\big((1+b)(\omega-\upsilon)-2\big)\Big)
\end{align*}
where $\nu_1=\sigma_1(z_1)$, $\upsilon:=\frac{1}{z_1-1}>0$ and $\omega:=\frac{1}{1-\nu_1}>0$, and $z_1$ is the first zero of $M(z)$.

With the help of the detailed proof in the Appendix \ref{app1} and \ref{app2}, we can similarly obtain $\frac{2(3+b)}{3(1+b)}<\omega-\upsilon<\frac{2}{1+b}$ and $R(z_1)>0$ for $z_1>0$ and $\frac{1-b}{2}<\nu_1<1$. It follows that
$$
\big(3(1+b)(\omega-\upsilon)-2(b+3)\big)R(z_1)>0,
$$
and
$$
\frac{b}{(1-b)(1+b)}\big((1+b)(\omega-\upsilon)-2\big)>0.
$$
That is $R(z)-R(\sigma_1(z))>0$ for $z>1$ and $\frac{1-b}{2}<\sigma_1(z)<1$.

For $\mathcal{P}_{\sigma_2}\left((\Big(\frac{G(u)}{u}\Big)'
\frac{1}{G'(u)}-\frac{1}{2u})G'(u)\right)$, we can also prove $P(u)-P(\sigma_2(u))>0$ for $u>0$ and $\sigma_2(u)<0$ in a similar way to case (i), where $P$ is given by \eqref{P}.

$\bullet$ For $0<c<1$, it can easily be seen that
$$
P(u)=\frac{1}{2(1-b^2)u^3}\left(\frac{l(u)}{G(u)+1}
-2cu-1)\right)
$$
Obviously, we have
$$
P'(u)=\frac{1}{2(1-b^2)u^4}\Big(\frac{3b^2u^2-3u^2-4cu-3}{\exp^{F_2(u)}}
+4cu+3\Big)\triangleq \frac{1}{2(1-b^2)u^4}\bar{P}(u).
$$
where
$$
\bar{P}(u)=\frac{3b^2u^2-3u^2-4cu-3}{\exp^{F_2(u)}}
+4cu+3.
$$
And for $u>-\sigma_2(u)>0$, we obatin $P(u)>P(-\sigma_2(u))$ due to $P'(u)>0$ for $u>0$. Moreover, by applying an analysis similar to the proof of case (i), we can obtain $P(\sigma_2(u))<P(-\sigma_2(u))$ for $\sigma_2(u)<0$. It follows that
$$
P(u)>P(-\sigma_2(u))>P(\sigma_2(u))
$$
for $u>0$.  That is $\mathcal{P}_{\sigma_2}\left((\Big(\frac{G(u)}{u}\Big)'
\frac{1}{G'(u)}-\frac{1}{2u})G'(u)\right)>0$ for $u>0$ with $0<c<1$.

Of course, for $-1<c<0$, we can also obtain $\mathcal{P}_{\sigma_2}\left((\Big(\frac{G(u)}{u}\Big)'
\frac{1}{G'(u)}-\frac{1}{2u})G'(u)\right)>0$ for $u>0$. Thus, $(H1)$ and $(H2)$ hold. The proof is completed.
\end{proof}

\subsection{The proof of cases (iii)-(iv)}
$\newline$

For the reversible Lotka-Volterra systems with complex invariant lines \eqref{lvb}, the first integral into the following form
$$
H(z,u)=F(z)+F(z)\cdot G(u),
$$
where
$$F(z)=\exp^{F_1(z)}=z^2\big(2z+\frac{(3b-1)}{(1-b)}\big)^{-\frac{b+1}{1-b}},$$
and
$$
G(u)=\exp^{F_2(u)}-1=(b+1)(1-3b)u^2.
$$
Similarly, the period function is as follows
$$
T(h)=\int_{\gamma_h}\frac{1}{(1-b)z\big(2z+\frac{(3b-1)}{1-b}\big)u}dz,
$$
where $h\in(h_0,h_s), \ \ h=\bar{H}(z,u)$, $\gamma_h\subset\{(z,u)| \bar{H}(z,u)=h\}$ and the center is $(1,0)$.

Without loss of generality, let
$$
\bar{H}(z,u)=H(z,u)-F(1)=F(z)-(\frac{1+b}{1-b})^{-\frac{b+1}{1-b}}+F(z)G(u)=\bar{h},
$$
then we have $\bar{H}(1,0)=0$ and $h\in(0,h_s)$. Thus, the first integral of system \eqref{lvb} is
$$
\bar{H}(z,u)=F(z)-\bar{a}+F(z)G(u)
$$
where $\bar{a}=(\frac{1+b}{1-b})^{-\frac{b+1}{1-b}}>0$.

Note that $T(h)=\int_{\gamma_h}\frac{1}{(1-b)z\big(2z+\frac{(3b-1)}{1-b}\big)u}dz$, since $1-b>0$ for $-1<b<0$ and $0<b<\frac{1}{3}$. Let $\bar{T}(h)=(1-b)T(h)$. That is to say, it suffices to prove that  $\bar{T}(h)=\int_{\gamma_h}\frac{1}{z\big(2z+\frac{(3b-1)}{1-b}\big)u}dz$
is monotone increasing. According to Theorem \ref{th-3-1},
we need to check that $(H1)$ and $(H2)$, where $g(z)=\frac{1}{z\big(2z+\frac{(3b-1)}{1-b}\big)}$.

\begin{proof}[The proof of case (iii)]
For $-1<b<0$, it is evident that
\begin{align*}
\mathcal{P}_{\sigma_2}\frac{G'(u)}{u}=&\frac{1}{2}\left(\frac{G'(u)}{u}
-\frac{G'(\sigma_2(u))}{\sigma_2(u)}\sigma'_2(u)\right)\\
=&\frac{1}{2}\Big(2(b+1)(1-3b)-2(b+1)(1-3b)\sigma'_2(u)\Big)>0,
\end{align*}
thanks to $\sigma'_2(u)<0$.

Moreover, we have
\begin{align*}
\mathcal{P}_{\sigma_1}\left(g(z)-\frac{\bar{L}(z)F'(z)}{2F^2(z)}\right)
=\frac{1}{2}\Big(\big(g-\frac{\bar{L}F'}{2F^2}\big)(z)
-\big(g-\frac{\bar{L}F'}{2F^2}\big)(\sigma_1(z))\sigma'_1(z)\Big).
\end{align*}
where
$$
\bar{L}(z)=
-\frac{z(1-b)}{b+1}(2z+\frac{3b-1}{(1-b)})^{-\frac{b+1}{(1-b)}},
$$
and
$$
\big(g-\frac{\bar{L}F'}{2F^2}\big)(z)
=\frac{(1-b)}{(b+1)z^2}.
$$
According to $\sigma'_1(z)<0$, for $1<z<+\infty$ and $\frac{1-3b}{2(1-b)}<\sigma_1(z)<1$, we obtain
$$
\mathcal{P}_{\sigma_1}\left(g(z)-\frac{\bar{L}(z)F'(z)}{2F^2(z)}\right)>0.
$$
for $z>1$.

The next step of the proof is to verify that $\mathcal{P}_{\sigma_1}Q(z)>0$.

Obviously, we have
$$
\mathcal{P}_{\sigma_1}Q(z)=\frac{Q(z)-Q(\sigma_1(z))\sigma'_1(z)}{2}
=\frac{F'(z)}{2}\big(\frac{Q(z)}{F'(z)}-\frac{Q(\sigma_1(z))}{F'(\sigma_1(z))}\big).
$$
Since $F'(z)>0$ for $z\in(1,+\infty)$, if we can prove that
$$
\frac{Q}{F'}(z)-\frac{Q}{F'}(\sigma_1(z))>0,
$$
for $z\in(1,+\infty)$ and $\sigma_1(z)\in(\frac{1-3b}{2(1-b)},1)$, then it immediately follows that $\mathcal{P}_{\sigma_1}Q(z)>0$ for $z\in(1,+\infty)$.

Let $R(z):=\frac{Q}{F'}(z)$. It is clear that
$$
R(z)=-\frac{(2z+\frac{3b-1}{(1-b)})((b+1)z^2
+(3b-1)(z-1)^2)
-(b+1)(2z+\frac{3b-1}{(1-b)})^{\frac{b+1}{1-b}+1}
\big(\frac{b+1}{1-b}\big)^{-\frac{b+1}{1-b}}}{4(b+1)(\frac{3b-1}{1-b})^2z(z-1)^3}.
$$
Expanding the function $R(z)$ near $z=1$, we can get that
$$
R(z)=-\frac{2b(1-b)}{3(b+1)(1-3b)}+\frac{2b^2(1-b)}{3(1-3b)(b+1)^2}(z-1)+O((z-1)^2)
$$
It follows that  $R(z)$ is strictly monotonically increasing near $z=1$. That is
$$
R(z)-R(\sigma_1(z))>0
$$
near $z=1$.

Let $M(z):=R(z)-R(\nu)$, where $\nu=\sigma_1(z)$. it follows that $M(z)>0$ near $z=1$ and $M(z)$ is continuous on $[1,+\infty)$ and differentiable in $(1,+\infty)$. Similar to the proof of case (i), we only need to verify that $M'(z=z_1)=R'(z_1)-R'(\nu_1)\frac{F'(z_1)}{F'(\nu_1)}>0$, where $z_1$ is the first zero of $M(z)$ and $\nu_1=\sigma_1(z_1)$.
According to the fact that $F(z)=F(\nu)$ and $R(z_1)=R(\nu_1)$, it follows that
$$
R'(z)=\frac{4(2b-1)z^2+2(1-7b)z+3b-1}
{z(z-1)(2z+\frac{3b-1}{(1-b)})}R(z)-\frac{2b(1-b)}{(1-3b)(1+b)z(z-1)},
$$
and
\begin{align*}
M'(z_1)&=\frac{(z_1-1)(\frac{1}{z_1-1}+\frac{1}{1-\nu_1})}
{z_1(1-b)(2z+\frac{3b-1}{(1-b)})}\cdot\\
&\Big(\big(3(b+1)\omega-2(3-b)\big)R(z_1)
+\frac{2b(1-b)}{(1-3b)(1+b)}\big((1+b)\omega-2(1-b)\big)\Big),
\end{align*}
where $\omega=\frac{1}{1-\nu_1}-\frac{1}{z_1-1}$. The result $M'(z_1)>0$ will be proved if we can show
\begin{equation}\label{3w}
\frac{2(3-b)}{3(b+1)}<\omega<\frac{2(1-b)}{1+b}, \ R(z)>0, \text{for} z>0.
\end{equation}
The detailed proof of \eqref{3w} is given in the Appendix \ref{app3}.

It remains to show that $\mathcal{P}_{\sigma_2}\left((\Big(\frac{G(u)}{u}\Big)'
\frac{1}{G'(u)}-\frac{1}{2u})G'(u)\right)>0$. It is easy to show that
$$
(\Big(\frac{G(u)}{u}\Big)'
\frac{1}{G'(u)}-\frac{1}{2u})G'(u)=0.
$$
According to Theorem \ref{th-3-1}, if
$$ {\rm(H2)} \
\mathcal{P}_{\sigma_1}\left(g(z)-\frac{\bar{L}(z)F'(z)}{2F^2(z)}\right)
\mathcal{P}_{\sigma_2}\left((\Big(\frac{G(u)}{u}\Big)'
\frac{1}{G'(u)}-\frac{1}{2u})G'(u)\right)=0,
$$
then from $ {\rm(H1)} \ \mathcal{P}_{\sigma_1}Q(z)\mathcal{P}_{\sigma_2}\frac{G'(u)}{u}>0$ we can also obtain $T'(h)>0$. We have thus proved the theorem.
\end{proof}

\begin{proof}[The proof of case (iv)]
Similar to the proof of case (iii), for $0<b<\frac{1}{3}$, it is evident that
$$
\mathcal{P}_{\sigma_2}\frac{G'(u)}{u}=\frac{1}{2}\left(\frac{G'(u)}{u}
-\frac{G'(\sigma_2(u))}{\sigma_2(u)}\sigma'_2(u)\right)>0,
$$

$$
\mathcal{P}_{\sigma_1}\left(g(z)-\frac{\bar{L}(z)F'(z)}{2F^2(z)}\right)
=\frac{1}{2}\Big(\big(g-\frac{\bar{L}F'}{2F^2}\big)(z)
-\big(g-\frac{\bar{L}F'}{2F^2}\big)(\sigma_1(z))\sigma'_1(z)\Big)>0,
$$

$$
\mathcal{P}_{\sigma_1}Q(z)=\frac{Q(z)-Q(\sigma_1(z))\sigma'_1(z)}{2}
=\frac{F'(z)}{2}\big(\frac{Q(z)}{F'(z)}-\frac{Q(\sigma_1(z))}{F'(\sigma_1(z))}\big)>0,
$$
and

$$
\mathcal{P}_{\sigma_2}\left((\Big(\frac{G(u)}{u}\Big)'
\frac{1}{G'(u)}-\frac{1}{2u})G'(u)\right)=0.
$$
That is $T'(h)>0$.
\end{proof}

Based on the above discussion for case (i)-(iv), we have proved that for case $Q_1$, the period function of the center of the generalized Lotka-Volterra systems \eqref{or} is monotone increasing.

\section{Conclusion}

In this paper, to discuss the monotonicity of the period function of the generalized Lotka-Volterra systems \eqref{or} with complex invariant lines, we propose a new criterion, and apply this criterion to prove that the period function is indeed monotonically increasing. So far, the conjecture proposed by Chicone \cite{Chicone3} concerning  the monotonicity of the period function
of the generalized Lotka-Volterra systems ($Q_3^{LV}$) in quadratic integrable systems has been completely solved. However, the conjecture concerning the monotonicity of the period function of the reversible quadratic systems ($Q_3^R$) remains unsolved, and there is currently no effective criterion for determining the number of critical periods. This is a challenging open problem that many scholars have considered, as seen in \cite{Gasull,Li22,Manosas,Marin2022,Jordi2}.

\appendix

\section{The computation of \eqref{r1}}\label{app1}

For ease of notation, denote $z:=z_1$ and $\nu:=\nu_1$. To verify $\frac{2}{1+b}<\omega-\upsilon<\frac{2(3+b)}{3(1+b)}$,
for $0<b<1$, $\upsilon:=\frac{1}{z-1}>0$ and $\omega:=\frac{1}{1-\nu}>1$, let
$B(s)$ be an auxiliary function defined as follows
\begin{equation}
\begin{split}
B(s)=\ln{\frac{F(1-\frac{1}{s+\omega-\upsilon})}{F(1+\frac{1}{s})}},
\end{split}
\end{equation}
where
$$
F(z)=\frac{z^2}{(2z+b-1)^{b+1}}, \ \ F(z)=F(\nu),
$$
and $B(s)$ is an analytic function on $[\upsilon,+\infty)$.
It is easy to see that
$$B(\upsilon)=\ln{\frac{F(\nu)}{F(z)}}=0, $$
and
$\lim\limits_{s\to\infty}B(s)=0$, where $z=1+1/\upsilon$ and $\nu=1-1/\omega$.

By Rolle's theorem, there exists $\eta>\upsilon$ such that $B'(\eta)=0$. And we have
\begin{small}
\begin{align*}
B'(s)&=2(1-b)\big(\frac{1}{s(1+s)\big(2+(1+b)s\big)}\\
&-\frac{1}{(s+\omega-\upsilon)(s+\omega-\upsilon-1)
\big((1+b)(s+\omega-\upsilon)-2\big)}\big).
\end{align*}
\end{small}
It follows that
$$
\frac{1}{\eta(1+\eta)\big(2+(1+b)\eta\big)}
=\frac{1}{(\eta+\omega-\upsilon)(\eta+\omega-\upsilon-1)
\big((1+b)(\eta+\omega-\upsilon)-2\big)}.
$$
Let $\alpha=\omega-\upsilon$, we obtain
$$
\frac{1}{\eta(1+\eta)\big(2+(1+b)\eta\big)}
=\frac{1}{(\eta+\alpha)(\eta+\alpha-1)
\big((1+b)(\eta+\alpha)-2\big)}>0.
$$
That is
$$
\eta(1+\eta)\big(2+(1+b)\eta\big)=(\eta+\alpha)(\eta+\alpha-1)
\big((1+b)(\eta+\alpha)-2\big).
$$

Treating the above $\eta$ as a fixed constant, we can verify that the right-hand side of the above equation $(\eta+\alpha)(\eta+\alpha-1)
\big((1+b)(\eta+\alpha)-2\big)$ is increasing with respect to $\alpha$.

Denote $\sigma:=\eta(1+\eta)\big(2+(1+b)\eta\big)$. If $\alpha:=\frac{2}{b+1}$, we have
$$
(\eta+\frac{2}{b+1})(\eta+\frac{2}{b+1}-1)
\big((1+b)(\eta+\frac{2}{b+1})-2\big)-\sigma=
-2b\eta\left(\eta+\frac2{b+1}\right)<0.
$$
and if $\alpha:=\frac{2(3+b)}{3(1+b)}$, we have
$$
(\eta+\frac{2(3+b)}{3(1+b)})(\eta+\frac{2(3+b)}{3(1+b)}-1)
\big((1+b)(\eta+\frac{2(3+b)}{3(1+b)})-2\big)-\sigma=
\frac{4b(b+3)(3-b)}{27(b+1)^2}>0.
$$
It follows that
$$
\frac{2}{b+1}<\alpha<\frac{2(3+b)}{3(1+b)}.
$$
That is
$$
\frac{2}{1+b}<\omega-\upsilon<\frac{2(3+b)}{3(1+b)}.
$$
Similarly, for $-1<b<0$, we obtain
$$
\frac{2(3+b)}{3(1+b)}<\omega-\upsilon<\frac{2}{1+b}.
$$

\section{The computation of $R(z_1)<0$ for $z_1>1$ for case (i)}\label{app2}
For ease of notations, denote $z:=z_1$.
For $R(z)$, we have
\begin{align*}
R(z)&=-\frac{(2z+b-1)(2bz^2-2bz+b+2z-1)-(2z+b-1)^{b+2}(b+1)^{-b}}{4(b+1)(b-1)^2 z(z-1)^3}\\
&\triangleq-\frac{A(z)}{4(b+1)(b-1)^2 z(z-1)^3},
\end{align*}
where
$$
A(z)=(2z+b-1)(2bz^2-2bz+b+2z-1)-(2z+b-1)^{b+2}(b+1)^{-b}.
$$
If $A(z)>0$, then $R(z)<0$ for $z>1$ due to $\lim\limits_{z\to1}R(z)=\frac{b}{3(b^2-1)}<0$ and
$4(b+1)(b-1)^2 z(z-1)^3>0$. Let $\mu=\frac{2z+b-1}{1+b}>1$, we have
$$
A(\mu):=(1+b)^2\mu\Big(1+(1+b)(\mu-1)+\frac{b(1+b)}{2}(\mu-1)^2-\mu^{b+1}\Big)
\triangleq(1+b)^2\mu\bar{A}(\mu),
$$
where
$$
\bar{A}(\mu)=1+(1+b)(\mu-1)+\frac{b(1+b)}{2}(\mu-1)^2-\mu^{b+1}.
$$
It is straightforward to show that
$$
\bar{A}(1)=\bar{A}'(1)=0, \ \ \bar{A}''(\mu)=b(1+b)(1-\mu^{b-1})>0, \mu>1.
$$
It follows that $\bar{A}(\mu)>0$. That is $R(z)<0$ for $z>1$.

\section{The computation of \eqref{3w} }\label{app3}
Similar to the proof in Appendix \ref{app1}, let
$$B(s):=\ln\frac{F(1-\frac{1}{s+\omega})}{F(1+\frac{1}{s})},$$
where $\omega=\frac{1}{1-\nu}-\frac{1}{z-1}$ and $B(s)$ is an analytic function on $[\frac{1}{z-1},+\infty)$.
It can be easily be seen that
$$
B(s=\frac{1}{z-1})=\ln\frac{F(\nu)}{F(z)}=0
$$
and $\lim\limits_{s\to\infty}B(s)=0$, where $F(z)=z^2\big(2z+\frac{(3b-1)}{(1-b)}\big)^{-\frac{b+1}{1-b}}$, $F(z)=F(\nu)$.

By Rolle's theorem, there exists $\eta>\frac{1}{z-1}$ such that $B'(\eta)=0$. And we have
\begin{equation}\label{e1}
\eta(\eta+1)(\frac{1+b}{1-b}\eta+2)
=(\eta+\omega)(\eta+\omega-1)\big(\frac{1+b}{1-b}(\eta+\omega)-2\big)>0.
\end{equation}
In addition, we observe that for $\omega\leq1$, the above equality \eqref{e1} cannot hold since $\eta+\omega\leq\eta+1$, $\eta+\omega-1\leq\eta$ and $\frac{1+b}{1-b}(\eta+\omega)-2<\frac{1+b}{1-b}\eta+2$. Thus, we obtain $\omega>1$.
Moreover, the equation \eqref{e1} can be written as
$$
\frac{1}{1-b}\eta(\eta+\omega)\big(3(1+b)\omega-2(3-b)\big)
+\omega(\omega-1)(\frac{1+b}{1-b}\omega-2)=0.
$$
Now that $\frac{1}{1-b}\eta(\eta+\omega)>0$ and $\omega(\omega-1)>0$, it follows that
$$
\big(3(1+b)\omega-2(3-b)\big)(\frac{1+b}{1-b}\omega-2)<0.
$$
Therefore, we have
$$
\frac{2(3-b)}{3(b+1)}<\omega<\frac{2(1-b)}{1+b}, \ \ b\in(-1,0),
$$
and
$$
\frac{2(1-b)}{1+b}<\omega<\frac{2(3-b)}{3(b+1)}, \ \ b\in(0,\frac{1}{3}).
$$

In addition, for $R(z)$, we have
$$
R(z)=\frac{(\frac{1+b}{1-b})^{-\frac{1+b}{1-b}}(2z+\frac{3b-1}{1-b})}
{4(\frac{3b-1}{1-b})^2z(z-1)^3}\cdot A(z),
$$
where
$$
A(z)=(2z+\frac{3b-1}{1-b})^{\frac{1+b}{1-b}}
-(\frac{1+b}{1-b})^{\frac{1+b}{1-b}}\big(2z-1+\frac{4b}{1+b}(z-1)^2\big),
$$
and
$$
A'(z)=\frac{2(1+b)}{1-b}(2z+\frac{3b-1}{1-b})^{\frac{2b}{1-b}}
-(\frac{1+b}{1-b})^{\frac{1+b}{1-b}}\big(2+\frac{8b}{1+b}(z-1)\big),
$$

$$
A''(z)=\frac{8b(1+b)}{(1-b)^2}
\Big((2z+\frac{3b-1}{1-b})^{\frac{3b-1}{1-b}}-(\frac{1+b}{1-b})^{\frac{3b-1}{1-b}}\Big).
$$
For $-1<b<0$, it is clear that $A''(z)>0$ for $z>1$. Due to $A'(1)=A(1)=0$, it follows that $A(z)>0$ and $R(z)>0$ for $z>1$.
Similarly, for $0<b<\frac{1}{3}$, we obtain $R(z)<0$ for $z>1$.

\section*{Declaration of competing interest}

We declare that we have no known competing financial interests or personal relationships that could have appeared to influence the work reported in this paper.

\section*{Acknowledgements}
We are grateful for all comments that helped to improve the manuscript. This work was supported by the National Natural Science Foundation of China under Grant
No. 12571192. The second author is supported by National Natural Science Foundation of China (No. 12501228), the 111 Project (No.D23017), and Program for Science and Technology Innovative Research Team in Higher Educational Institutions of Hunan Province of China.

\end{document}